\pdfoutput=1
\documentclass[11pt]{article}
\usepackage[letterpaper,margin=1in]{geometry}
\usepackage[T1]{fontenc}
\usepackage{lmodern}
\usepackage{graphicx}
\usepackage{amsmath,amssymb,amsthm}
\usepackage{booktabs}
\usepackage{array}
\usepackage[labelfont=bf,labelsep=period,font=small]{caption}
\usepackage{xcolor}
\usepackage{pgfplots}
\pgfplotsset{compat=1.18}
\usepackage{xspace}
\usepackage[hidelinks]{hyperref}

\definecolor{vizCobalt}{HTML}{1A6BFF}   
\definecolor{vizNavy}{HTML}{0E2A5C}     
\definecolor{vizTeal}{HTML}{0D8A9C}     
\definecolor{vizSky}{HTML}{4FA3FF}      
\definecolor{vizIndigo}{HTML}{5658DD}   
\definecolor{vizMist}{HTML}{C6D8F0}     
\definecolor{vizSlate}{HTML}{8A99B0}    
\definecolor{vizInk}{HTML}{222222}      
\definecolor{vizMuted}{HTML}{6A7382}    
\definecolor{vizBorder}{HTML}{DDE3EC}   
\definecolor{vizGrid}{HTML}{ECEFF4}     
\definecolor{vizSurface}{HTML}{F7F9FC}  

\pgfplotsset{
  dls axis/.style={
    axis lines*=left,
    axis x line*=bottom,
    y axis line style={draw=none},
    x axis line style={draw=vizBorder, line width=0.6pt},
    tick style={draw=none},
    ymajorgrids=true,
    xmajorgrids=false,
    grid style={solid, line width=0.45pt, draw=vizGrid},
    tick label style={font=\footnotesize, text=vizMuted},
    label style={font=\small, text=vizInk},
    title style={font=\small, text=vizInk, yshift=2pt},
    legend style={
      draw=none, fill=none,
      font=\footnotesize, text=vizInk,
      cells={anchor=west},
    },
  },
}

\makeatletter
\newdimen\dls@xL \newdimen\dls@xR \newdimen\dls@yB \newdimen\dls@yT
\newdimen\dls@w  \newdimen\dls@h  \newdimen\dls@r
\def\pgf@plot@ybar@handler#1{%
  \pgfkeysvalueof{/pgf/at begin bar}%
  \pgf@process{#1}%
  \dls@yT=\pgf@y
  \expandafter\dls@w\pgfplotbarwidth@\relax
  \dls@xL=\pgf@x
  \advance\dls@xL by-.5\dls@w
  \advance\dls@xL by\pgfplotbarshift@\relax
  \dls@xR=\dls@xL
  \advance\dls@xR by\dls@w
  \begingroup\pgfplotyzerolevelstreamnext\endgroup
  \dls@yB=\pgf@x
  \dls@h=\dls@yT
  \advance\dls@h by-\dls@yB
  \ifdim\dls@h>0.1pt
    \dls@r=1.8pt
    \ifdim\dls@h<\dls@r \dls@r=\dls@h \fi
    \ifdim.5\dls@w<\dls@r \dls@r=.5\dls@w \fi
    \pgfpathmoveto{\pgfqpoint{\dls@xL}{\dls@yB}}%
    \pgfpathlineto{\pgfqpoint{\dls@xL}{\dimexpr\dls@yT-\dls@r\relax}}%
    \pgfpathquadraticcurveto{\pgfqpoint{\dls@xL}{\dls@yT}}{\pgfqpoint{\dimexpr\dls@xL+\dls@r\relax}{\dls@yT}}%
    \pgfpathlineto{\pgfqpoint{\dimexpr\dls@xR-\dls@r\relax}{\dls@yT}}%
    \pgfpathquadraticcurveto{\pgfqpoint{\dls@xR}{\dls@yT}}{\pgfqpoint{\dls@xR}{\dimexpr\dls@yT-\dls@r\relax}}%
    \pgfpathlineto{\pgfqpoint{\dls@xR}{\dls@yB}}%
    \pgfpathclose
  \fi
  \pgfkeysvalueof{/pgf/at end bar}%
}
\makeatother

\theoremstyle{remark}

\newcommand{\R}{\mathbb{R}}
\newcommand{\Sym}{\mathcal{S}}
\newcommand{\tr}{\operatorname{tr}}
\newcommand{\vecop}{\operatorname{vec}}
\newcommand{\inner}[2]{\langle #1, #2\rangle}
\newcommand{\lmax}{\lambda_{\max}}

\newcommand{\QPB}{\mathrm{QPB}}
\newcommand{\DNN}{\mathrm{DNN}}
\newcommand{\DNNp}{\mathrm{DNN}^{+}}
\newcommand{\GL}{\mathrm{GL}}

\newcommand{\cognac}{\texttt{cognac}\xspace}
\newcommand{\candor}{\texttt{candor}\xspace}

\title{Solving large quadratic assignment problems\\ with extended doubly nonnegative bounds}
\author{Nathan W. Brixius\thanks{\href{mailto:nathan.brixius@airbnb.com}{\texttt{nathan.brixius@airbnb.com}}} \and Jean-Pierre Goux\thanks{\href{mailto:jpgoux@biosphere-economics.com}{\texttt{jpgoux@biosphere-economics.com}}}}
\date{}

\begin{document}
\maketitle
\begingroup\renewcommand\thefootnote{}\footnote{Submitted December 6, 2026.}\addtocounter{footnote}{-1}\endgroup

\begin{abstract}
The quadratic assignment problem (QAP) remains among the hardest combinatorial
optimization problems to solve to proven optimality. In a companion paper
\cite{dnnplus}, the first author introduced $\DNNp$, a certified and
strengthened doubly nonnegative (DNN) lower bound. Here we describe \cognac, a
branch-and-bound solver built around $\DNNp$, together with \candor, its
parallel execution layer on reclaimable cloud platforms. Extending the
quadratic programming bound ($\QPB$) solver of Anstreicher, Brixius, Goux, and
Linderoth \cite{abgl} to this regime, we develop a three-stage node bounding
policy pairing $\QPB$, $\DNN$, and cutting-plane $\DNNp$; a new family of
branching rules; and a fault-tolerant parallel cloud architecture supporting
parent-to-child warm starts. On a single laptop, \cognac solves the classic
2000 landmark nug30 in 82.8 seconds; on cloud fleets under \candor, it reduces
the search tree for sko42 by $105\times$ compared to the 2021 proof of Fujii et
al.\ (57,451 nodes in 279 CPU-hours) and proves optimality for four previously
unsolved QAPLIB problems: tho40 (240,516), wil50 (48,816), tai50b
(458,821,517), and tai60b (608,215,054).
\end{abstract}

\section{Introduction}

The quadratic assignment problem (QAP) in ``Koopmans--Beckmann'' form is to
\[
  \min_{\pi}\ \sum_{i=1}^n\sum_{k=1}^n a_{ik}\,b_{\pi(i),\pi(k)}
  + \sum_{i=1}^n c_{i,\pi(i)},
\]
where $a_{ik}$ is the flow between facilities $i$ and $k$, $b_{jl}$ is the
distance between locations $j$ and $l$, $c_{ij}$ is the fixed cost of assigning
facility $i$ to location $j$, and $\pi(i) = j$ if facility $i$ is assigned to
location $j$. In matrix form,
\begin{equation}\label{eq:qap}
  \begin{array}{rl}
  \mathrm{QAP}(A,B,C): & \min\ \tr(AXB^T + C)X^T\\
  & \ \text{s.t.}\ \ X\in\Pi,
  \end{array}
\end{equation}
where $\Pi$ is the set of $n\times n$ permutation matrices. Standard benchmark
instances are collected in QAPLIB \cite{qaplib}; for surveys see
\cite{burkardsurvey,loiola}.

The QAP is NP-hard, and in practice has long stood at the boundary of what exact
combinatorial optimization can achieve. Almost all successful exact solvers are
branch-and-bound (B\&B) algorithms, and advances on QAPLIB have come from
pairing stronger lower bounds with larger computational platforms. Following
Hahn et al.'s solution of kra30a \cite{hhjgr}, in 2000--2002 Anstreicher,
Brixius, Goux, and Linderoth \cite{abgl} combined the convex quadratic
programming bound ($\QPB$) of \cite{ab01,ba01} with a master--worker grid
implementation over Condor and MW \cite{condor,mw} to solve nug30, kra30b,
kra32, and tho30---four of the earliest general symmetric QAPLIB instances of
size $n \ge 30$ to be proved optimal, requiring from 2.7 to 17.5 CPU-years on
hundreds of heterogeneous workstations. Over the following two decades,
level-2 reformulation--linearization (RLT2) bounds on GPU clusters solved
tai35b and tai40b \cite{goncalves,datenagi}, and Fujii et al.\ \cite{fujii}
deployed a Lagrangian doubly nonnegative (DNN) relaxation at every node of a
parallel supercomputer search to solve tai30a, tai35b, tai40b, and sko42---the
last requiring 6.02 million nodes and 737,280 core-hours on 5,184 cores. Larger
benchmark instances such as tho40, wil50, tai50b, and tai60b remained open.

In a companion paper \cite{dnnplus},\footnote{We are aware of the recent
preprint of Hou, Nguyen, and Toh \cite{quads} (November~27, 2026), which also
introduces a branch-and-bound solver for QAP based on $\DNN$. Our work was
conducted independently: the standalone certified $\DNN$ bound was committed to
\cognac on October~28, 2026 (GitHub commit \texttt{a57cc962}) and integrated
into branch and bound two hours later (commit \texttt{f5e5c516}).} the first
author introduced $\DNNp$, an extension of the
facially reduced DNN relaxation \cite{zkrw,owx,graham} that strengthens the
bound with \emph{regional} triangle inequalities imposed inside an alternating
direction method of multipliers (ADMM) by cutting-plane projection
\cite{dmswz}, evaluates a dual Gilmore--Lawler certificate at every check so
that a solve may stop as soon as it clears the cutoff, and warm-starts each
child from its parent's multipliers, conditioned primal matrix, and active cut
pool. At the root, $\DNNp$ closes 25\% to 33\% of the remaining DNN gap on
large grid instances and 82\% to 99.5\% on Taillard's clustered tai$n$b
instances.

Putting $\DNNp$ to work inside a complete B\&B solver, which we call \cognac,
is not a matter of substituting one bounding subroutine for another. In the
2000 solver \cite{abgl}, a $\QPB$ node on nug30 took roughly 18~ms of reference
HP9000~C3000 time (29~ms raw worker time), reduced costs eliminated a large
share of children during branching, and fathoming rose gradually through depth
10 to 12. With $\DNNp$ on problems of size $n = 40$ to $60$, a node takes 9 to
33 seconds on average, $\QPB$ sits 10\% to 30\% below the incumbent and
eliminates zero children across the top half of the tree, and $\DNNp$ fathoms
95\% to 99\% of nodes at peak depths (over 97\% overall). Three consequences
shape the algorithm presented here:
\begin{enumerate}
\item \emph{Three-stage node bounding and early stopping.} Every node passes
  through $\QPB$, an uncut (or frozen-pool) $\DNN$ solve, and---only within a
  selected gap zone---a cutting-plane $\DNNp$ phase. Because $\DNNp$ iterations
  are expensive, rules for abandoning hopeless solves, handing over a cut phase
  to branching, and scheduling ADMM penalties across cold, warm, and cut phases
  govern total search time.
\item \emph{New branching rules and $\DNN$ strong branching.} Classic dual-based
  rules degenerate when $\QPB$ cannot fathom children, whereas $\DNN$'s own
  outer-assignment reduced costs vanish near optimality by complementary
  slackness. We develop branching rules that use $\DNN$ marginals, full-matrix
  covariance energy, exponential size scores on child $\QPB$ bounds, and
  $\DNN$ strong branching with exact early abandonment.
\item \emph{Reclaimable cloud execution with large warm states (\candor).}
  Replacing a free, heterogeneous computational grid (Condor/MW) with metered,
  homogeneous, reclaimable cloud instances eliminates processor normalization
  and silent preemption, while multi-megabyte parent warm-start states require
  a stateless coordinator backed by a persistent queue, ledger, and
  deduplicated object store.
\end{enumerate}

The remainder of this paper is organized as follows. Section~\ref{sec:bnb}
describes the B\&B algorithm in \cognac: the three-stage bounding policy, the
branching rules, $\DNN$ strong branching, and complete search strategies.
Section~\ref{sec:parallel} describes \candor, our parallel cloud execution
layer for reclaimable instances, and summarizes parallel performance on the
large runs. Section~\ref{sec:results} reports computational results on the 2000
landmarks, on previously solved larger benchmarks, on four previously open
QAPLIB instances (tho40, wil50, tai50b, and tai60b), and on the remaining
frontier. Section~\ref{sec:concl} concludes.

\paragraph{Notation.} We use $\tr A$ to denote the trace of a square matrix
$A$, and $\inner{A}{B} = \tr(AB^T)$. For symmetric matrices $A$ and $B$ we use
$B \succeq A$ to denote that $B - A$ is positive semidefinite, and $B \succ A$
to denote that $B - A$ is positive definite. We use $e$ to denote a vector of
arbitrary dimension with each component equal to one. The Kronecker product of
matrices $A$ and $B$ is denoted $A \otimes B$. For an $n\times n$ matrix $X$,
$\vecop(X)$ denotes the vector in $\R^{n^2}$ obtained by stacking the columns
of $X$ atop one another, in the natural order. For an $N\times N$ symmetric
matrix $A$, $\lmax(A)$ denotes the largest eigenvalue of $A$, and $\Sym^N$
denotes the set of $N\times N$ symmetric matrices. At a B\&B node with $m$ free
facilities, the reduced subproblem has matrices $A, B \in \R^{m\times m}$,
linear cost $C\in\R^{m\times m}$, and constant shift $s$. Its lifted
representation has dimension $N = m^2+1$, lifted cost $L\in\Sym^N$, primal
matrix $Y\in\Sym^N$, dual multiplier $Z\in\Sym^N$, and face basis
$V\in\R^{N\times K}$ with $K = (m-1)^2+1$; we write $\bar{x}_{ij} = Y_{0,(ij)}$
to distinguish relaxation marginals from binary assignment variables $x_{ij}$,
and use 0-based local indices $i,j\in\{0,\dots,m-1\}$ for subproblem entries.
We denote the incumbent value by $v$, the fathoming tolerance by $\Delta$, the
\emph{cutoff} by $\tau = v - \Delta$, the root cheap lower bound by $z_0$, and
the optimal value of a problem by its name, such as $\mathrm{QAP}(A,B,C)$.

\section{The branch-and-bound algorithm}\label{sec:bnb}

The \cognac solver descends directly from the serial B\&B code of
\cite{ba01,abgl}. Each node of the search tree corresponds to a partial
assignment fixing $n - m$ facilities to locations, leaving a reduced problem
$\mathrm{QAP}(A,B,C)$ of size $m$ plus an accumulated constant $s$. Subproblems
with $m \le 3$ are solved directly by enumeration; larger subproblems enter the
three-stage bounding and branching pipeline summarized in
Figure~\ref{fig:nodeloop}.

\begin{figure}[t]
\centering
\begin{tikzpicture}
\node[
  draw=vizBorder, line width=0.75pt,
  rounded corners=6pt,
  fill=vizSurface,
  inner xsep=13pt, inner ysep=11pt,
  text=vizInk,
  path picture={
    \fill[vizCobalt]
      (path picture bounding box.north west)
      rectangle ([yshift=-2.6pt]path picture bounding box.north east);
  }
] {\begin{minipage}{0.91\textwidth}
\small
{\color{vizNavy}\textbf{Procedure} \textsc{EvaluateNode}}($\alpha$, incumbent $v$, tolerance $\Delta$)\par
\vspace{5pt}{\color{vizBorder}\hrule height 0.5pt}\vspace{4pt}
\begin{enumerate}\setlength{\itemsep}{3pt}\renewcommand{\labelenumi}{\textcolor{vizCobalt}{\textbf{\arabic{enumi}.}}}
\item Let $\tau = v - \Delta$. If $z_{\text{inh}}(\alpha) > \tau$, discard $\alpha$ and return.
\item If $m \le 3$, solve directly by enumeration, update $v$, and return.
\item Reduce $(A, B, C, s)$ using extended-precision downward rounding.
\item \emph{Stage~1 ($\QPB$):} Compute $(z_{\QPB}, U, X)$ by Frank--Wolfe (warm-started from parent $X$); set $z_{\text{node}} \leftarrow \max(z_{\text{inh}}(\alpha), z_{\QPB})$. If $z_{\text{node}} > \tau$, fathom.
\item \emph{Stage~2 ($\DNN$):} If depth, gap, and finite-$v$ gates hold, build warm start $(Z^c, Y^c)$ and remapped inherited cut pool from parent, run certified Phase-1 $\DNN$, and set $z_{\text{node}} \leftarrow \max(z_{\text{node}}, z_{\DNN})$. If $z_{\text{node}} > \tau$, fathom.
\item \emph{Stage~3 ($\DNNp$):} If $\tau - z_{\DNN} \le \zeta\max(1,|v|)$ and depth permits, run CP-ADMM from Phase-1 state with scheduled give-up, handover, or stall stop. Set $z_{\text{node}} \leftarrow \max(z_{\text{node}}, z_{\DNNp})$. If $z_{\text{node}} > \tau$, fathom; else export active cuts ($\mu_t > 0$) and final $(Z, Y)$.
\item \emph{Branch:} Select a line via $\DNN$ strong branching (if active) or the active rule of Table~\ref{tab:rules}; eliminate children with $z_{\QPB} + U_{ij} \ge \tau$; attach shared warm-start record to surviving children and push onto the stack.
\end{enumerate}
\end{minipage}};
\end{tikzpicture}
\caption{Three-stage node evaluation and branching lifecycle.}\label{fig:nodeloop}
\end{figure}

\subsection{Three-stage node bounding: \texorpdfstring{$\QPB$, $\DNN$, and $\DNNp$}{QPB, DNN, and DNN+}}\label{sec:bounding}

\paragraph{Stage 1: The quadratic programming bound.}
For symmetric $A$ and $B$, every node with $m \ge 4$ is first bounded by the
convex quadratic programming bound $\QPB(A,B,C)$ of \cite{ab01} (or by $\GL$ on
instances such as ste36a/b/c where $\QPB$ is negative at the root):
\begin{equation}\label{eq:qpb}
  \begin{array}{rl}
  \QPB(A,B,C) = s + \min & \vecop(X)^T Q\,\vecop(X) + \inner{C}{X}
    + \tr(S_{\QPB}) + \tr(T_{\QPB})\\
  \text{s.t.} & Xe = X^Te = e,\quad X \ge 0,
  \end{array}
\end{equation}
where $Q = (B\otimes A) - (I\otimes S_{\QPB}) - (T_{\QPB}\otimes I)$ and the
symmetric matrices $S_{\QPB}, T_{\QPB}$ are constructed from the spectral
decompositions of $V_m^T A V_m$ and $V_m^T B V_m$ (with the columns of
$V_m\in\R^{m\times(m-1)}$ spanning $e^\perp$) so that $Q$ is positive
semidefinite on the null space of $Xe = X^Te = e$ and
$\tr(S_{\QPB}) + \tr(T_{\QPB})$ equals the minimal eigenvalue inner product of
\cite{ab01}. As in \cite{ba01,abgl}, \eqref{eq:qpb} is solved approximately by
Frank--Wolfe (FW) iterations, periodically refreshing $(S_{\QPB}, T_{\QPB})$ to
tighten the relaxation. Any number of FW iterations yields a valid lower bound
$z_{\QPB}$ and a nonnegative dual matrix $U\in\R^{m\times m}$ satisfying
\begin{equation}\label{eq:qpbdual}
  s + \tr(AXB^T + C)X^T \;\ge\; z_{\QPB} + \inner{U}{X}
  \qquad\text{for all } X\in\Pi.
\end{equation}
Consequently, fixing facility $i$ to location $j$ gives a child lower bound of
at least $z_{\QPB} + U_{ij}$, and if $z_{\QPB} + U_{ij} \ge \tau$ the child can
be eliminated during branching.

Several refinements to the 2000 $\QPB$ implementation were made before adding
$\DNNp$: (i) each child's FW iterate is warm-started from its parent's final
doubly stochastic matrix $X$ by deleting the fixed row $d_i$ and column $d_j$
and setting
$X^1_{rc} = X_{ij} + X_{i,d_j}X_{d_i,j}/(1 - X_{d_i,d_j})$ when
$X_{d_i,d_j} < 1$;
(ii) the solver tracks and returns the best paired $(z_{\QPB}, U)$ across all
$(S_{\QPB}, T_{\QPB})$ refresh phases rather than only the final iterate; and
(iii) the reduced shift $s$ and linear term $C$ are accumulated in extended
precision with directed downward rounding so that cancellation cannot inflate
subproblem bounds.

\paragraph{Why $\QPB$ and $\DNN$ divide labor.}
Although $\QPB$ rarely fathoms nodes at the top of large trees, it remains
essential for two reasons. First, $\QPB$ is two to three orders of magnitude
cheaper than $\DNN$, so it handles easy deep subproblems and provides cheap
one-step child bounds for lookahead branching. Second, the reduced-cost matrix
$U$ of \eqref{eq:qpbdual} can be paired \emph{only} with $z_{\QPB}$ and never
with a $\DNN$ bound, while the dual reduced costs of $\DNN$'s own outer
assignment certificate \cite[Section~3.1, eq.~(11)]{dnnplus} are nearly flat at
convergence by complementary slackness. Conversely, $\QPB$ predicts $\DNN$
fathoming well: across all 225 depth-2 nodes of nug30, $\QPB$ achieves an area
under the ROC curve of 0.990 for predicting which nodes $\DNN$ fathoms. Our
code therefore keeps $\QPB$'s $(z_{\QPB}, U, X)$ for elimination, branching
lookahead, and deep tails, while using $\DNN$ and $\DNNp$ to fathom and to
supply primal branching signals ($\bar{x}$ and full-$Y$ covariance).

\paragraph{Stage 2: Phase-1 $\DNN$ bound.}
If the node is not fathomed by Stage~1 ($z_{\text{node}} \le \tau$, where
$z_{\text{node}}$ is the maximum of the inherited bound, the parent-predicted
bound, and $z_{\QPB}$), a finite incumbent exists ($v < 10^{99}$), the depth
lies in $[d_{\min}, d_{\max}]$ (or carries a positive depth-extension counter
$e_{\text{ext}} > 0$ inherited from an unfathomed ancestor at $d_{\max}$,
default $e_{\text{ext}} = 20$), and the node's root-normalized relative gap
$g = (v - z_{\text{node}})/\max(v - z_0, 10^{-9})$ is at most $g_{\max}$, the
node invokes the certified $\DNN$ solver of \cite{dnnplus}.

When the parent saved a warm-start state $(Z, Y)$, the child initializes its
multiplier and primal matrix for the fixed assignment $(i,j)$ (using 0-based
local indices $i,j\in\{0,\dots,m-1\}$, parent lifted index $r = 1 + im + j$,
and child-to-parent index map $\sigma$):
\begin{align}
  Z^c_{ab} &= Z_{\sigma(a),\sigma(b)}, \qquad
  Z^c_{0a} = Z^c_{a0} = Z_{0,\sigma(a)} + Z_{r,\sigma(a)}, \qquad
  Z^c_{00} = Z_{00} + 2Z_{0r} + Z_{rr}, \label{eq:warmz}\\
  q_a &= \begin{cases}
    \mathrm{clip}_{[0,1]}(Y_{r,\sigma(a)} / Y_{rr}), & Y_{rr} \ge 0.05,\\
    \mathrm{clip}_{[0,1]}(Y_{0,\sigma(a)}), & \text{otherwise},
  \end{cases} \nonumber\\
  Y^c_{0a} &= Y^c_{a0} = Y^c_{aa} = q_a, \qquad
  Y^c_{ab} = \mathrm{clip}_{[0,1]}\!\left(Y_{\sigma(a),\sigma(b)}
    \sqrt{\frac{q_a q_b}{Y_{\sigma(a),\sigma(a)}Y_{\sigma(b),\sigma(b)}}}\right)
  \quad (a\ne b), \label{eq:warmy}
\end{align}
with $Y^c_{ab} = 0$ if the denominator is below $10^{-12}$. The transformation
\eqref{eq:warmz} preserves $\inner{Z}{Y}$ identically on all child
permutations. If the parent exported an active regional cut pool
$\{(G_t, h_t, \mu_t)\}$ and cut-pool inheritance is enabled, any inequality
whose three facilities remain free is remapped to the child's free indices
(restricting each region $S$ to the free locations and dropping empty or full
regions), and Phase~1 solves the $\DNN$ relaxation with the frozen lifted cost
$L + \sum_t \mu_t G_t$ and adjusted shift $s - \sum_t \mu_t h_t$.

\paragraph{Stage 2 early stopping: give-up, confirmation, and crossing checks.}
As noted in \cite{dnnplus}, the certified bound is evaluated every 10
iterations (optionally skipping the Cholesky test when the polyhedral proxy
cannot clear $\tau$, while always certifying check~1, any prospective fathom,
and the exit state). A solve stops immediately as soon as the certified value
exceeds $\tau$. To avoid wasting iterations on nodes that will not fathom,
Phase~1 checks a \emph{give-up rule} once the iteration count $t$ reaches a
floor $t_{\text{gu}}$ (separately configurable for cold starts, e.g.\ 200--300,
and warm starts, e.g.\ 100). Let $b(t)$ be the best certified bound through
iteration $t$ and $W = 50$ iterations. With $d_1 = b(t) - b(t-W)$ and
$d_2 = b(t-W) - b(t-2W)$, define the damped gain ratio
\[
  \gamma_{\text{gu}} = \begin{cases}
    \min(d_1/d_2,\, 0.95), & d_2 > 0,\\
    0.95, & d_2 \le 0,\ d_1 > 0,\\
    0, & d_2 \le 0,\ d_1 \le 0.
  \end{cases}
\]
The default rule abandons the solve if five times the geometric tail still
misses the cutoff:
\begin{equation}\label{eq:giveup}
  b(t) + 5\,d_1\,\frac{\gamma_{\text{gu}}}{1-\gamma_{\text{gu}}} \;<\; \tau .
\end{equation}
An optional gap-ratio test instead stops if
$(\tau - b(t))/(\tau - b(t-W))$ exceeds a threshold. If \eqref{eq:giveup}
triggers while the remaining gap $\tau - b(t)$ is within a confirmation zone
(default $0.003\max(1,|\tau|)$), give-up is deferred once by 100 iterations to
prevent premature abandonment of slowly converging near-fathoms. Conversely,
when recent gains suggest the bound will cross $\tau$ before the next regular
check, up to two extra crossing certificates are scheduled within the
10-iteration interval (plus an optional check at iteration~5 on warm starts),
saving several iterations on quick fathoms.

\paragraph{Stage 3: The $\DNNp$ cutting-plane phase.}
If Phase~1 does not fathom and returns a finite bound $z_{\DNN}$ within the
\emph{cut zone} $\zeta > 0$,
\begin{equation}\label{eq:cutzone}
  \tau - z_{\DNN} \;\le\; \zeta\,\max(1, |v|),
\end{equation}
and the depth does not exceed the cut-phase depth limit, the node enters the
cutting-plane ADMM (CP-ADMM) of \cite[Section~4.5]{dnnplus}, warm-started from
Phase~1's $(Z, Y)$ and any inherited pool. Every 100 iterations, up to 1,000
most-violated regional triangle inequalities (violation $>10^{-4}$) are added
to the pool, and each $Y$-step applies Dykstra sweeps over the box and active
half-spaces, with the number of sweeps per iteration a configurable parameter
(matching \cite[Section~6]{dnnplus}). A guarded linear extrapolation on the
scaled cut multipliers and $Z$ every 100 iterations (reverted with halved step
if the certified bound drops after 30 guard iterations) is an optional
acceleration hyperparameter.

A cut phase that does not fathom must be stopped before its marginal bound gain
costs more than branching. Let $\delta_b(t) = \tau - b(t)$ denote the remaining
gap to the cutoff. Three stopping rules are checked in priority order:
\begin{enumerate}
\item \emph{Scheduled give-up:} stop if $t \ge T_k$ and $\delta_b(t) > G_k$ for
  any configured checkpoint $(T_k, G_k)$ above a minimum depth (used on the
  clustered tai$n$b instances and nug30).
\item \emph{Economic handover:} let $u_{\text{ho}} = 10^{-3}\max(1, |\tau|)$,
  define the per-mille gap $\tilde{g} = \delta_b(t)/u_{\text{ho}}$, and model
  the expected work of the $m$ children (in iteration-equivalents) as
  $C(\tilde{g}) = m(c_0 + c_1 \tilde{g} + c_2\max(\tilde{g}, 0)^P)$. Let
  $t_0$ be the first regular check at which $b(t)$ improves over Phase~1's
  bound. Once $t \ge \max(W, 200)$, stop after 400 flat iterations if no
  improvement has occurred; otherwise, once $t \ge t_0 + W$, compute the recent
  bound rate $\dot{b} = \max(0, b(t) - b(t-W))/W$ and stop whenever both the
  projected payback exceeds a factor $\Phi$ of the children's cost and the
  marginal cost reduction falls below $\kappa$:
  \begin{equation}\label{eq:handover}
    \Phi\,\delta_b(t) \;>\; \dot{b}\,C(\tilde{g})
    \qquad\text{and}\qquad
    \dot{b}\,\frac{dC}{d\delta_b} \;<\; \kappa
  \end{equation}
  (omitting the second condition when $\kappa = 0$). Economic handover governs
  our large grid runs (Table~\ref{tab:recipes}), with
  $(c_0, c_1, c_2, \Phi, W, P, \kappa)$ configured by instance family.
\item \emph{Default stall rule:} when handover is not set, stop for $t \ge W$
  (default $W = 900$) if $\delta_b(t) > 3\max(0, b(t) - b(t-W))$.
\end{enumerate}
If the cut phase ends without fathoming and made progress (or inherited a
pool), all inequalities with strictly positive final multiplier $\mu_t > 0$ are
exported to the parent warm-start record, and the cut phase's final $(Z, Y)$
replaces Phase~1's state so children inherit both the tightened multipliers and
the active cuts.

\paragraph{Penalty schedules.}
With the lifted cost scaled to $\max|L| = 1$ and base penalty
$\beta_0 = \theta\,m/3$ (with $\theta$ and multipliers $(\omega, \omega_c)$
summarized in Table~\ref{tab:recipes}), the ADMM penalty $\beta$ is scheduled
by phase:
\begin{itemize}
\item \emph{Cold Phase~1:} fixed at $\beta_0$, or optionally starting at
  $\frac{5}{3}\beta_0$ and dropping to $\beta_0$ at the first eigensolver
  refresh after iteration~60.
\item \emph{Warm Phase~1:} fixed at $\omega\,\beta_0$ ($\omega \in [0.25, 0.36]$),
  taking larger dual steps from a warm multiplier.
\item \emph{Cut phase:} fixed at $\omega_c\,\beta_0$ ($\omega_c \in [0.70, 2.88]$),
  stabilizing dual updates as thousands of inequalities enter. On near-misses
  whose Phase-1 gap $\tau - z_{\DNN}$ already lies below a configurable
  threshold, the cut phase stays at $\omega\,\beta_0$ to avoid the 30--150
  iteration transient of a penalty jump.
\end{itemize}
Because $Z$ is stored unscaled by $\beta$ and Dykstra corrections rescale by
$\beta_{\text{last}}/\beta$ on entry, penalty changes preserve multiplier
invariance.

\paragraph{Fathoming tolerance and scope of certification.}
Before symmetrizing $A$ or $B$, the solver tests whether
$(\sum|a_{ik}|)\max|b_{jl}| + \sum|c_{ij}| + |s| < 2^{53}$ and whether all data
are integral (and whether every permutation objective is necessarily even:
symmetric $A, B$ with even shift, diagonal products, and linear costs). It sets
$\Delta = 1.95$ for exact even-integer instances (nug, tho, sko, wil),
$\Delta = 0.95$ for exact non-even integer instances (tai$n$b), and
$\Delta = 0$ otherwise, leaving a $0.05$ cushion below the next strictly better
objective value. Any user-supplied initial incumbent is rounded up to the
objective grid so an off-parity upper bound cannot combine with $\Delta = 1.95$
to prune an optimal solution. As in \cite{abgl}, production runs start from
$\mathrm{BKV} + 2$ (even problems) or $\mathrm{BKV} + 1$ (non-even problems),
forcing the search to recover an optimal permutation in addition to proving
optimality. We note explicitly the scope of certification: every $\DNN$ and
$\DNNp$ fathom carries the explicit floating-point certificate of
\cite[Appendix~A]{dnnplus}, whereas $\QPB$ bounds, $\QPB$ reduced-cost
eliminations, and static symmetry reductions remain standard floating-point
computations as in \cite{abgl}. On the large grid instances solved here,
however, $\QPB$ accounts for at most 7 of 3.27 million fathoms (all deep in
the tree, at depths 21--38 where $m \in [12, 23]$) and eliminates no children
across the upper levels of the search.

\subsection{Branching rules}\label{sec:branching}

As in \cite{ba01,abgl}, \cognac uses polytomic branching: selecting either a
free facility $i$ (row branching, creating children $x_{ij} = 1$ for free
locations $j$) or a free location $j$ (column branching, creating children
$x_{ij} = 1$ for free facilities $i$). For problems with grid symmetries,
precomputed location sets $J_1$ (at the root) and $(J_2^{(k)}, J_3^{(k)})$
(at deeper nodes: if all fixed locations lie in $J_2^{(k)}$, restrict free
locations to $J_3^{(k)}$) eliminate symmetric children in $O(n)$ time. While
any symmetry remains active ($|J_3| < n$), only row branching is permitted and
all child sets, lookahead child evaluations, and $U$-based sums are restricted
to $j \in J_3$, whereas primal $\DNN$ line scores ($\sum_j \bar{x}_{ij}^2$ and
$y^{\text{cov}}$ below) sum over all $m$ free locations. Once symmetry is
broken, both rows and columns compete.

The 2000 solver relied on two $\QPB$ dual rules, Rules~2 and~4 (out of Rules
1--4 in \cite{ba01}). Introducing $\DNN$ and $\DNNp$ exposed two structural
changes that drove the evolution of Rules~8 through~12 in \cognac: first,
$\QPB$ reduced costs no longer fathom children near the top or middle of large
trees; second, $\DNN$ produces rich primal information---the marginals
$\bar{x}_{ij} = Y_{0,(ij)}$ and the full lifted matrix $Y$---at every
unfathomed node. Below we summarize the branching rules used in our
experiments.

\paragraph{Classic $\QPB$ rules (Rules~1--4).}
Let $N_f$ and $N_\ell$ denote the free facilities and active locations ($J_3$
under symmetry), with $m = |N_f|$.
\begin{itemize}
\item \emph{Rule~1 ($U$-sum):} Maximize the row or column sum of $\QPB$ duals
  $U_{ij}$, optionally weighted by the gap-reduction factor
  $\sum ((1 - w_{\text{gap}})\phi_{ij} + w_{\text{gap}})\phi_{ij}$ with
  $\phi_{ij} = \min(1, U_{ij}/(v - z_{\text{node}}))$ and
  $w_{\text{gap}} = 0.5$.
\item \emph{Rule~2 (max fathoms):} Maximize the number of children eliminated
  by $z_{\QPB} + U_{ij} \ge \tau$, breaking ties by the sum of $U_{ij}$ over
  unfathomed cells.
\item \emph{Rule~3 ($\QPB$ one-step strong branching):} Take the top
  $\mathrm{NBEST}$ rows and columns by Rule~1, compute child $\QPB$ bounds
  $z^{ij}$ (using $\mathrm{NFW3}$ FW iterations), update
  $U_{ij} \leftarrow z^{ij} - z_{\QPB}$, and apply Rule~1.
\item \emph{Rule~4 ($\QPB$ two-step lookahead):} Take the top $\mathrm{NBEST}$
  rows and columns by Rule~1; for each candidate cell $(i,j)$, compute child
  $\QPB$ bound $z^{ij}$ and child dual matrix $U^{(ij)}$, update
  $U_{ij} \leftarrow \max(U_{ij}, z^{ij} - z_{\QPB})$, let $u_1^*(i,j)$ be the
  largest active line sum in $U^{(ij)}$ (respecting child symmetry $J_3'$, rows
  only while symmetry remains), and maximize the Rule-1 parent baseline plus
  $\sum (|J_3'|(z_{\QPB} + U_{ij}) + u_1^*(i,j))$.
\end{itemize}
When $\QPB$ sits 18\% to 28\% below the incumbent, as on tai50b, Rule~2
produces zero fathoms on every line and degenerates into picking the same
location via its $U$-sum tie-breaker. Replacing Rule~2 with Rule~9 in the
bottom block of tai50b reduced total nodes by 19.3\% (from 8,216 to 6,629),
total CPU by 12.2\% (from 132.7 to 116.5~h in the November~18 controlled
comparison; later solver refinements lowered the identical 6,629-node tree to
104.0~h in Table~\ref{tab:large}), and bottom-block CPU by 42\%; on
tai60b, the same switch below depth~6 cut nodes by $3.3\times$ (331,149 to
99,947) and CPU by $3.3\times$ (3,596.9 to 1,088.3~h). Rule~2 was therefore
retired from all $\DNN$ recipes.

\paragraph{$\DNN$ marginal rules (Rules~8--9).}
At an unfathomed $\DNN$ node, the marginals $\bar{x}_{ij} = Y_{0,(ij)}$ form a
doubly stochastic matrix. A line whose mass is concentrated on a few entries
identifies a facility or location that the relaxation already commits to a
small set of choices, so branching on it forces the relaxation to resolve its
tightest conflict.
\begin{itemize}
\item \emph{Rule~8 ($\DNN$ marginal concentration):} Maximize
  $\sum_{j}\bar{x}_{ij}^2$ over rows $i$ and (without symmetry)
  $\sum_{i}\bar{x}_{ij}^2$ over columns $j$ at zero extra cost; fall back to
  Rule~4 if no $\DNN$ marginals exist.
\item \emph{Rule~9 (marginal shortlist + $\QPB$ lookahead):} Select the top $k$
  rows and top $k$ columns by $\sum \bar{x}_{ij}^2$ (shortlist width
  $k \in \{1, 2, \dots\}$) and choose among these $2k$ lines using Rule~4's
  two-step $\QPB$ lookahead (falling back to Rule~4 under symmetry or without
  $\DNN$).
\end{itemize}
Rule~8 cut nug30 CPU by 16\% over $\QPB$ lookahead, but regressed by 37\% on
nug28 where the top row and top column differed sharply in child quality;
Rule~9 with $k = 1$ hedged the choice, keeping $-13\%$ on nug30 while cutting
the nug28 regression to $+8\%$ and halving kra30b nodes (3,446 to 1,686).
Widening to $k = 2$ further reduced nodes by 20\% on tho40 depth-3 subtrees and
7\% to 18\% on wil50 depth-4 subtrees.

\paragraph{Exponential size-score lookahead (Rules~10--11).}
Rule~4 scores a candidate line by the \emph{sum} of its children's $\QPB$
bounds. On a $\DNNp$ tree, however, subtree size grows roughly exponentially in
a child's remaining shortfall: one weak child with a large shortfall dominates
thirty children that fathom immediately. Given child $\QPB$ bounds
$B_{ij}^{\text{eff}} = z_{\QPB} + U_{ij}^{\text{upd}}$ (updated in place from
one-step $\QPB$ lookahead) and shortfalls
$r_{ij} = \max(0,\, \tau - B_{ij}^{\text{eff}})$, let
$r_{\max} = \max_{(i,j)} r_{ij}$ over all evaluated candidate cells and
$G = \max(\tau - z_{\QPB},\, 10^{-9})$. With rate
$k_{\text{la}} = \alpha_{\text{la}} / G$ (fixed $\alpha_{\text{la}} > 0$,
typically $\alpha_{\text{la}} = 32$), we define the \emph{exponential size
score} of line $\ell$ by
\begin{equation}\label{eq:sizescore}
  S_{\text{size}}(\ell) \;=\;
  \sum_{\substack{c\in\ell \\ r_c > 0}}
  \exp\!\Big(\max\big(-700,\; k_{\text{la}}(r_c - r_{\max})\big)\Big),
\end{equation}
and select the line minimizing $S_{\text{size}}(\ell)$ (ties broken by Rule~4's
lookahead score, then rows over columns).
\begin{itemize}
\item \emph{Rule~10 (full-line size-score lookahead):} Evaluates
  \eqref{eq:sizescore} over the top $\mathrm{NBEST}$ rows and columns by
  parent $U$-sum---typically \emph{all} free lines ($\mathrm{NBEST} \ge m$) at
  depth~2, where the lookahead costs under 2\% of total CPU.
\item \emph{Rule~11 (marginal shortlist + size score):} Evaluates
  \eqref{eq:sizescore} on Rule~9's marginal shortlist of $k$ rows and $k$
  columns (falling back to Rule~10 under active symmetry or without $\DNN$).
\end{itemize}
On nug30 and tho30, Rule~10 cut nodes from 4,365 to 3,420 and from 14,815 to
8,581 respectively; on five depth-2 subtrees of sko42, using Rule~10 at depth~2
alone reduced nodes to $0.51\times$ and CPU to $0.70\times$ Rule~9. Rule~11
with $k = 2$ powers our 82.8~s nug30 speed record.

\paragraph{Hybrid covariance and $U_{\text{dB}}$ lookahead (Rule~12).}
Two weaknesses remained in Rules~9--11 for deeper nodes ($d \ge 3$): first,
$\sum\bar{x}_{ij}^2$ ignores off-diagonal correlations in the lifted matrix
$Y$, and second, the fixed exponent $\alpha_{\text{la}} = 32$ in
\eqref{eq:sizescore} does not adapt across instances whose $\QPB$ gaps differ
by a factor of three. \emph{Rule~12} addresses both with three ingredients:
\begin{enumerate}
\item \emph{Full-$Y$ covariance energy ($y^{\text{cov}}$):} For each free cell
  $p = (i,j)$ of the unfathomed $\DNN$ matrix $Y$, let $Y_{p,1:} \in \R^{m^2}$
  denote its row restricted to the $m^2$ assignment-indexed entries (excluding
  coordinate~0), and measure its residual covariance against the rank-one
  marginal product $\bar{x}_p\bar{x}$:
  \begin{equation}\label{eq:ycov}
    \mathrm{cov}^2(p) \;=\; \big\|Y_{p,1:} - \bar{x}_p\bar{x}\big\|_2^2,
    \qquad
    y^{\text{cov}}_{\text{row}}(i) = \sum_{j=0}^{m-1} \mathrm{cov}^2(i,j),\quad
    y^{\text{cov}}_{\text{col}}(j) = \sum_{i=0}^{m-1} \mathrm{cov}^2(i,j).
  \end{equation}
  Lines with high $y^{\text{cov}}$ carry the strongest quadratic coupling
  unresolved by the relaxation.
\item \emph{Smooth exponential parent-$U$ score ($U_{\text{dB}}$) and
  interleaved shortlist:} Over all active cells not eliminated by parent $U$,
  let $u_{\text{med}} = \max(\mathrm{median}(U_{ij}), 10^{-6})$ and
  $k_U = \frac{1}{2}\ln(\max(m,2))/u_{\text{med}}$. Define
  \begin{equation}\label{eq:udb}
    U_{\text{dB}}(i) \;=\;
    \sum_{\substack{j\in N_\ell \\ z_{\QPB}+U_{ij} < \tau}}
    \exp\!\big(\max(-700,\, -k_U \max(0, U_{ij}))\big)
  \end{equation}
  (and analogously $U_{\text{dB}}(j)$ for columns; smaller is better, ties
  broken by larger unweighted $U$-sum). Candidate rows (and columns) are formed
  by rank-interleaving the descending $y^{\text{cov}}$ order and the ascending
  $U_{\text{dB}}$ order without duplicates, keeping $k$ lines per side (or
  $\mathrm{NBEST}$ rows under symmetry, or $\mathrm{NBEST}$ lines per side
  ranked by pure $U_{\text{dB}}$ when $\DNN$ did not run).
\item \emph{Self-calibrating size score and 28\% loose-$\QPB$ gate:} Instead of
  a fixed $\alpha_{\text{la}}$, Rule~12 evaluates \eqref{eq:sizescore} with
  \begin{equation}\label{eq:selfcal}
    k_{\text{la}} \;=\; \frac{\ln(\max(m,2))}{\Delta_{\text{med}}},
    \qquad
    \Delta_{\text{med}} = \max\!\Big(\mathrm{median}_{(i,j)\in\mathcal{C}}
      \max(0, U_{ij}^{\text{upd}}),\; 10^{-6}\Big),
  \end{equation}
  where the median is taken over the evaluated candidate cells $\mathcal{C}$,
  so that a median child $\QPB$ gain reduces the exponential weight by a factor
  of $m$. Because $\QPB$ child bounds lose discriminating power when $\QPB$ is
  very loose, Rule~12 applies a \emph{28\% gate}: whenever $\bar{x}$ is
  available and $\tau - z_{\QPB} > 0.28\max(|\tau|, 1)$, it delegates to
  Rule~9 with $k = 1$ (or Rule~4 under symmetry).
\end{enumerate}
In simultaneous same-commit fleet runs on sko42, replacing Rule~9 ($k = 1$)
from depth~3 down with Rule~12 ($k = 2$) cut nodes by 15.1\% (67,641 to
57,451) and CPU by 10.2\% (310.4 to 278.7 EPYC core-hours); on single-machine
benchmarks it likewise reduced nodes and CPU on tho30 (31.2\% / 16.5\%) and
nug30 (19.9\% / 13.3\%). On tai50b, where the $\QPB$ gap exceeds 28\% through
depth~4, Rule~12 ($k = 2$) increased nodes by 7.6\% (6,629 to 7,135), so we use
Rule~12 on grid instances and keep Rule~9 on tai$n$b. Table~\ref{tab:rules}
summarizes the branching rules.

\begin{table}[t]\centering
\caption{Summary of branching rules used in \cognac. Under active symmetry
($|J_3| < n$), all rules branch on rows only and restrict child sets, lookahead
evaluations, and $U$-based sums to $J_3$ (primal $\DNN$ scores sum over all $m$
locations; Rule~9 falls back to Rule~4, Rule~11 to Rule~10).}\label{tab:rules}
\footnotesize\setlength{\tabcolsep}{4pt}
\begin{tabular}{rllll}
\toprule
Rule & Era & Signals used & Candidate lines & Selection criterion\\
\midrule
1 & 2000 & $\QPB$ dual $U$ & All free rows/cols & Max (weighted) $U$-sum\\
2 & 2000 & $\QPB$ $(z_{\QPB}, U)$ & All free rows/cols & Max eliminated children (ties: unfath.\ $U$-sum)\\
3 & 2000 & $U, X$, child $\QPB$ $z^{ij}$ & Top $\mathrm{NBEST}$ by Rule~1 & Rule~1 on updated $U_{ij} = z^{ij}-z_{\QPB}$\\
4 & 2000 & $U, X$, child $z^{ij}, U^{(ij)}$ & Top $\mathrm{NBEST}$ by Rule~1 & Max 2-step $\QPB$ lookahead score\\
\midrule
8 & 2026 & $\DNN$ marginals $\bar{x}$ & All free rows/cols & Max $\sum \bar{x}_{ij}^2$ (zero extra cost)\\
9 & 2026 & $\bar{x}$, child $\QPB$ & Top $k$ rows/cols by $\sum\bar{x}_{ij}^2$ & Rule~4 2-step lookahead\\
10 & 2026 & $U, X$, child $\QPB$ & Top $\mathrm{NBEST}$ (typ.\ all) & Min exponential size score \eqref{eq:sizescore}\\
11 & 2026 & $\bar{x}$, child $\QPB$ & Top $k$ rows/cols by $\sum\bar{x}_{ij}^2$ & Min exponential size score \eqref{eq:sizescore}\\
12 & 2026 & $y^{\text{cov}}$, $U_{\text{dB}}$, child $\QPB$ & Interleaved $y^{\text{cov}} / U_{\text{dB}}$ & Min self-calibrating \eqref{eq:selfcal}; 28\% $\QPB$ gate\\
\bottomrule
\end{tabular}
\end{table}

\subsection{Doubly nonnegative strong branching}\label{sec:sb}

As in \cite{brixius2000,ba01}, we observe that strong branching is effective in
making improved branching choices at the top of the tree. At depths~0 and~1 of
a large search, a single branching decision governs tens to thousands of
CPU-hours, making the upfront cost of $\DNN$ strong branching small relative to
the subtrees below it. When active at a node whose $\DNN$ solve did not fathom
(and optionally gated by minimum $\DNN$ relative gap), our strong branching
procedure operates as follows.

\paragraph{Shortlist, scoring, and exact early abandonment.}
The procedure selects $\mathrm{take}$ rows (and $\mathrm{take}$ columns when
symmetry is broken) with the highest marginal score $\sum_j \bar{x}_{ij}^2$,
where $\mathrm{take} = m$ at the roots of tho40 and sko42 (evaluating every
row) and $\mathrm{take} = \min(k_{\text{sb}}, m)$ at depth~1 (with
$k_{\text{sb}} = 4$). Each candidate cell $(a,b)$ (respecting symmetry mask
$J_3$ and skipping cells already eliminated by $\QPB$) is bounded by a
warm-started $\DNN$ solve (inheriting the parent's active cut pool, if any) for
at most $T_{\text{sb}} = 150$ iterations, stopping if it fathoms, with no
give-up and no cut phase. Cells shared by a candidate row and column are
evaluated at most once. Each evaluated child yields shortfall $r_{ab} = 0$ if
fathomed, else $\max(0,\, \tau - \max(z_{\text{inh}}, z_{\DNN}^{(ab)}))$.

Let $d_{\max} = \max(\tau - z_{\text{node}}, 10^{-9})$ be the parent's known
shortfall. Each candidate line $\ell$ is scored by the power sum
\begin{equation}\label{eq:sbscore}
  S_{\text{pow}}(\ell) \;=\;
  \sum_{c\in\ell,\, r_c > 0} \left(\frac{r_c}{d_{\max}}\right)^{\!P},
\end{equation}
and the line with the smallest score wins (ties broken by higher marginal
score). Our cloud runs use $P = 8$ at the root (where no child fathoms and the
worst-child tail dominates) and $P = 1$ (plain shortfall sum) at depth~1.
The children of the chosen line are then bounded in the ordinary way.

Because every term in \eqref{eq:sbscore} is nonnegative, strong-branching work
can be cut with \emph{zero approximation error} by \emph{exact early
abandonment}: candidate lines are examined in decreasing marginal score, cells
within each line are ordered by increasing predicted child $\QPB$ bound
$z_{\QPB} + U_{ab}$ (so that the largest shortfalls appear first), and a line
is abandoned as soon as its partial sum exceeds the best complete line's score.
On the sko42 root, exact early abandonment reduced depth-0 node time by 57.8\%
(from 17,523~s to 7,386~s, evaluating 213 of 504 possible child solves).

Empirically, strong branching pays net CPU whenever the subtree below a node
costs at least 5 to 8 times a single firing; on small trees such as tho30 it
cut nodes by 22.2\% over Rule~12 while increasing total CPU by 13.6\%. Note
that on tho40 and wil50 strong branching's tree-size benefit was not measured
directly (no full solve was run under the lines it replaced).

\subsection{Complete strategies}\label{sec:strategies}

Unless another machine is named, all CPU times reported in this paper are
unnormalized solver CPU hours on one core of a fully loaded AMD EPYC~9R14
processor, which we call \emph{EPYC core-hours}. In \cite{abgl}, gap-dependent
strategy blocks drove the entire search, dynamically stepping down FW budgets
and switching between Rules~4 and~2 as relative gaps shrank. With $\DNNp$
active across nearly all depths, strategy selection simplifies into clean depth
tiers: $\DNN$ strong branching at depths~0--1, full-line Rule~10 at depth~2,
and Rule~9 or Rule~12 from depth~3 down (Table~\ref{tab:recipes}). On wil50,
root strong branching was omitted (Rule~4 picked the root facility in 1.6~s,
whereas root strong branching cost 14.7 serial CPU-hours to decide a near-tie),
while depth-1 strong branching ran in parallel across all 15 depth-1 orbits.

\begin{table}[t]\centering
\caption{Production bounding and branching strategies for large QAPLIB
instances. $\theta$: ADMM penalty parameter ($\beta_0 = \theta m/3$);
$(\omega, \omega_c)$: warm and cut-phase penalty multipliers; $\zeta$: cut zone
\eqref{eq:cutzone}; SB: $\DNN$ strong branching depths; d2 / d3+: branching
rules at depth~2 and from depth~3 down ($k$: marginal/hybrid shortlist width).}\label{tab:recipes}
\footnotesize\setlength{\tabcolsep}{3.0pt}
\begin{tabular}{lccccclll}
\toprule
Problem & $\DNN$ depths & $\theta$ & $(\omega, \omega_c)$ & $\zeta$ & Cut stop & SB & d2 & d3+\\
\midrule
tho40 & $0\text{--}38$ & 0.21 & $(0.36, 2.88)$ & 0.060 & Handover & d0 (all), d1 ($k_{\text{sb}}{=}4$) & Rule~9 ($k{=}2$) & Rule~9 ($k{=}2$)\\
sko42 & $0\text{--}40$ & 0.30 & $(0.25, 1.40)$ & 0.025 & Handover & d0 (all), d1 ($k_{\text{sb}}{=}4$) & Rule~10 (all) & Rule~12 ($k{=}2$)\\
wil50 & $1\text{--}48$ & 0.30 & $(0.25, 0.70)$ & 0.012 & Handover & d1 ($k_{\text{sb}}{=}4$) & Rule~10 (all) & Rule~9 ($k{=}2$)\\
tai50b & $0\text{--}48$ & 0.21 & $(0.36, 2.88)$ & 1.000 & Give-up 2400 & none & Rule~9 ($k{=}1$) & Rule~9 ($k{=}1$)\\
tai60b & $0\text{--}58$ & 0.21 & $(0.36, 2.88)$ & 1.000 & Give-up 1000 & none & Rule~9 ($k{=}1$) & Rule~9 ($k{=}1$)\\
\bottomrule
\end{tabular}
\end{table}

\section{Parallel execution with \texorpdfstring{\candor}{candor}}\label{sec:parallel}

\subsection{From computational grids to reclaimable cloud computing}\label{sec:cloud}

In \cite{abgl}, solving nug30 and tho30 required assembling an opportunistic
\emph{computational grid} of over 2,500 workstations and supercomputer nodes
across eight institutions using Condor \cite{condor}, Globus, and the MW
master--worker library \cite{mw}. As noted in \cite[Section~4]{abgl}, such
grids were dynamically available, unreliable (workstations vanished without
warning when owners returned, producing 19,063 machine joins during nug30),
weakly linked over the wide-area Internet, and strongly heterogeneous (speeds
varied by $24\times$, requiring per-worker benchmark tasks to normalize CPU
time).

Twenty-six years later, the computations of Section~\ref{sec:results} ran under
\candor on rented processors of a commercial cloud provider, sold from spare
capacity that the provider may reclaim at short notice. For our purposes this
platform has four defining properties:
\begin{itemize}\setlength{\itemsep}{2pt}
\item \emph{Available on demand.} A fleet of several hundred cores joins a run
  within minutes.
\item \emph{Reclaimed at short notice.} Any worker host may be withdrawn at any
  time after a two-minute interruption warning and replaced automatically.
\item \emph{Metered.} Every held processor is charged whether or not it is
  computing: idle cores, free in 2000, are paid for here.
\item \emph{Homogeneous within a type.} Every worker in a run uses the same
  processor model, core count, and linear algebra library, eliminating
  benchmark normalization.
\end{itemize}
Every $\DNN$ and $\DNNp$ bound is certified independently on whatever machine
computes it, so proof validity does not depend on architecture, but node
counts and CPU times are directly comparable only within one processor family.

Our cloud runs execute under \candor on homogeneous 64-core AMD EPYC~9R14
reclaimable instances (one single-threaded solver process, or \emph{slot}, per
core, alongside a dedicated coordinating host), backed by three persistent
services used as abstract building blocks: a message \emph{queue}, a key-value
\emph{ledger}, and an \emph{object store}. At the same time, moving from $\QPB$
to $\DNNp$ introduces a systems constraint absent in 2000: \emph{state size}.
In 2000, a nug30 node took roughly 18~ms of reference HP9000~C3000 time (29~ms
raw worker time), its task descriptor held a few hundred bytes, and one task
processed $10^5$ to $10^6$ nodes. In 2026, a node averages 9 to 33~s, a work
unit holds tens of nodes, and each branched parent's warm-start state $(Z, Y)$
occupies 10.3~MB in single precision at $m = 40$ and 21.3~MB at $m = 48$, plus
its active cut pool. Table~\ref{tab:grid_vs_cloud} summarizes the contrast.

\begin{table}[t]\centering
\caption{Architectural comparison between the 2000 Condor/MW computational grid
\cite{abgl} and \candor.}\label{tab:grid_vs_cloud}
\footnotesize\setlength{\tabcolsep}{4pt}
\begin{tabular}{>{\raggedright\arraybackslash}p{2.4cm}>{\raggedright\arraybackslash}p{6.0cm}>{\raggedright\arraybackslash}p{6.2cm}}
\toprule
Dimension & 2000 Condor/MW Grid \cite{abgl} & \candor\\
\midrule
Compute substrate & Heterogeneous opportunistic workstations across 8 sites ($24\times$ speed spread, free) & Homogeneous reclaimable cloud instances (AMD EPYC~9R14, on-demand and metered)\\
Orchestration & Stateful C++ master (MWDriver); task pool in master memory & Stateless coordinator backed by a persistent queue, ledger, and object store\\
Fault tolerance & Silent preemption (19,063 joins on nug30); 15-min master checkpoints & 2-min warning $\to$ clean drain + periodic checkpoints; replayable per-merge totals\\
Node cost \& state & $\sim$18~ms/node (C3000, $\QPB$); bytes/node; $10^5$--$10^6$ nodes/task & 9--33~s/node ($\DNNp$); 10--21~MB parent state (single precision); tens of nodes/unit\\
Fleet \& efficiency & nug30: 653 avg (1,009 max) workers, 92--93\% available-worker efficiency & tho40/wil50: 263 slots, $\eta = 93.7\%$ / $91.4\%$ nominal-fleet efficiency\\
\bottomrule
\end{tabular}
\end{table}

\paragraph{Performance metrics and parallel efficiency.}
For each run, \emph{slots} denotes the nominal number of solver processes for
which the fleet is sized; \emph{wall time} runs from queue initialization after
the serial root pass to the merge of the final unit; and \emph{CPU time} is the
sum of solver CPU seconds over all merged units plus the root node, reported in
unnormalized EPYC core-hours. We define the \emph{parallel efficiency} of a run
by
\begin{equation}\label{eq:eta}
  \eta \;=\; \frac{\text{CPU time}}{\text{slots} \times \text{wall time}}.
\end{equation}
Because the denominator charges every planned slot across the entire wall time
(including reclamation replacements and pauses), \eqref{eq:eta} is stricter
than the available-worker efficiency reported in \cite[Section~4.2]{abgl}.
Including the serial root's CPU in the numerator adds at most 0.52 percentage
points on the short runs (tai50b, sko42) and at most 0.07 percentage points on
tai60b, tho40, and wil50; any CPU lost between a unit's last checkpoint and an
unexpected worker loss is excluded from both the numerator and the reported
node counts.

\subsection{Design goals and architecture}\label{sec:coord}

The master--worker solver of \cite{abgl} was organized around four goals:
keeping the arrival rate of worker requests small, keeping the master's service
rate high, avoiding large messages, and balancing the load. On a metered,
reclaimable cloud platform with multi-second $\DNNp$ nodes and multi-megabyte
warm-start states, \candor instead strives to:
\begin{itemize}\setlength{\itemsep}{2pt}
\item[(I)] lose little work when a worker is reclaimed;
\item[(II)] keep sibling nodes together;
\item[(III)] store and move the state of each parent node once;
\item[(IV)] leave no slot idle.
\end{itemize}
Goal~(I) follows from short-notice reclamation, Goals~(II) and~(III) from the
size of the parent warm-start state, and Goal~(IV) from the fact that every
idle slot on a metered fleet is paid for.

To address these four goals, \candor decouples coordination from computation
behind a stateless \emph{coordinator} interacting with workers exclusively
through the persistent queue, ledger, and object store. A \emph{work unit} is a
list of consecutive open nodes from a depth-first stack. A solver process works
on its unit depth-first for a fixed CPU budget (20 minutes in our production
runs) and then returns any remaining open nodes together with its statistics
and best solution. When a unit finishes, the coordinator merges its statistics
into atomic run totals, validates any improved incumbent by recomputing its
exact integer objective from the original problem matrices (propagating updates
periodically to active workers), and splits returned open nodes into new units
using running per-depth CPU averages to target the 20-minute budget.

\emph{Goal~(I).} Each solver process checkpoints its unfinished stack
periodically to the object store (together with incremental progress logs for
multi-hour depth-1 strong-branching nodes so resumed attempts do not repeat
completed child solves). On receiving a two-minute interruption warning, a
worker signals its solver processes to exit cleanly at the end of the node in
progress and returns their open stacks as ordinary finished units, uploading
the latest checkpoint for any process still inside a long node. Work units are
claimed via leases and conditional ledger updates keyed on an attempt counter:
a worker uploads all outputs before conditionally marking its attempt complete,
and each finished unit receives a unique sequence number when merged.
Superseded or duplicate attempts are discarded automatically, so every unit
enters the totals exactly once, and the coordinator itself holds no private
state---if restarted, it reads the last saved totals and replays any subsequent
merges in sequence order while workers continue uninterrupted.

\emph{Goals~(II) and~(III).} Because returned stacks are split into consecutive
segments, sibling nodes remain in the same unit except where a split boundary
falls. Rather than embedding $(Z, Y)$ inline in every open node, each parent
warm-start state is stored once in single precision in the object store under a
content-addressed hash, and open nodes carry only a compact reference. Workers
upload newly created parent states once and fetch only those missing locally
(falling back cleanly to a cold start if an object is absent, which affects
speed but never bound validity). The coordinator never reads or decodes parent
states and garbage-collects unreferenced objects using only unmerged units.

\emph{Goal~(IV).} The queue maintains two priority lanes: a \emph{large} lane
for units containing a node at depth~$\le 4$ (which root the largest subtrees)
and a \emph{small} lane for deeper units, with workers polling the large lane
first. To keep every slot supplied without waiting on barrier checkpoints, the
coordinator splits returned units more finely whenever the waiting queue falls
below twice the fleet size, and whenever slots sit idle with an empty queue it
instructs the longest-running active units to return their remaining open
stacks at the next node boundary. As in \cite{abgl}, sustaining high service
rate at scale also requires that every coordinator operation per merged
unit---including queue-depth checks and state reclamation---cost $O(1)$ time
independent of the cumulative number of finished units in the run.

\paragraph{Exactness and reproducibility.}
Every unit file embeds a hash over all bounding and branching settings, and
\cognac refuses to resume under mismatched settings. Under a fixed incumbent on
one processor family, when parent warm-start states are shipped in exact double
precision, serial, resumed, and fault-injected distributed runs produce
bit-for-bit identical node, fathom, and iteration totals (verified across
automated fault-injection tests including worker kills, checkpoint resumes, and
coordinator restarts). Two practical caveats apply to production runs: when an
incumbent improves during a run, the exact nodes visited depend on when each
unit receives the update; and production runs store parent states in single
precision to halve storage and transfer volume, so a restored node does not
start from the exact double-precision iterate of a serial run. A production run
therefore executes one valid search of the tree rather than reproducing a
serial run node for node; optimality is unaffected because every fathoming
$\DNN$ and $\DNNp$ bound is independently certified regardless of its starting
point \cite{dnnplus}.

\subsection{Parallel performance on the large runs}\label{sec:throughput}

Table~\ref{tab:eff} summarizes the parallel execution of our five headline
cloud solves under \candor (Section~\ref{sec:results}). On the two largest
computations (tho40 and wil50), \candor sustained parallel efficiencies $\eta$
of 93.7\% and 91.4\% across 263 slots over 1 to 5 days, absorbing up to 23
worker reclamations and all coordinator restarts inside the reported wall time
(our initial 128-slot solve of tai60b likewise sustained $\eta = 92.6\%$ over
30.35 hours). For comparison, an earlier uninterrupted 64-slot run of tho40 on
a single on-demand instance (stopped after 51 hours before completion) achieved
$\eta = 98.8\%$, indicating that orchestration overhead itself is roughly 1\%.

\begin{table}[t]\centering
\caption{Parallel performance statistics for the five headline cloud solves
under \candor (AMD EPYC~9R14). Efficiency $\eta$ is defined by \eqref{eq:eta};
interruption notices count two-minute reclamations absorbed during each
run.}\label{tab:eff}
\small\setlength{\tabcolsep}{5pt}
\begin{tabular}{lrrrrrrr}
\toprule
 & & & Interr.\ & Wall time & EPYC & CPU per & \\
Problem & Slots & Units & notices & (hours) & core-h & unit (s) & $\eta$\\
\midrule
tai50b & 71 & 6,339 & 0 & 4.15 & 104.0 & 59 & 35.3\%\\
tai60b & 260 & 64,925 & 3 & 7.62 & 1,088.3 & 60 & 54.9\%\\
sko42 & 71 & 6,673 & 0 & 5.58 & 278.7 & 150 & 70.4\%\\
tho40 & 263 & 60,793 & 7 & 27.57 & 6,794.6 & 402 & 93.7\%\\
wil50 & 263 & 157,418 & 23 & 125.23 & 30,117.7 & 689 & 91.4\%\\
\bottomrule
\end{tabular}
\end{table}

Two structural effects explain the lower efficiencies on the smaller and
narrower trees. First, strong branching creates an Amdahl start-up phase: on
wil50, the 15 depth-1 children took 6.8 EPYC core-hours each on average,
leaving most of the 263 slots idle for the first three hours ($\sim 2\%$ of
total run time), whereas on sko42 (12 depth-1 children on 71 slots, 5.6 hours
total) that start-up phase accounts for most of the idle time ($\eta = 70.4\%$,
and 46.4\% on an earlier 135-slot run). Second, the narrow chain trees of
tai50b (6,629 nodes on 71 slots, $\eta = 35.3\%$, versus 47.2\% on 64 slots)
and tai60b (99,947 nodes on 260 slots, $\eta = 54.9\%$, which also waited
roughly an hour for initial worker capacity) have limited concurrency compared
with the wide grid trees of tho40 and wil50. Mean unit grain rose naturally
with problem difficulty---from 59~s on tai50b to 402~s (45 nodes/unit) on tho40
and 689~s (21 nodes/unit) on wil50---keeping the coordinator load modest (an
average of 21 merged units per minute on wil50). Across all five runs, every
worker reclamation and coordinator restart cost only wall time and never put an
optimality proof at risk: incomplete units were re-executed from checkpoints,
completed units were merged exactly once, and no run terminates while any unit
remains outstanding.

\section{Computational results}\label{sec:results}

We organize our computational results in four parts: revisiting the landmark
$n = 30$--32 problems first solved in \cite{abgl}, comparing against recent
exact solvers on larger previously solved instances, reporting the first
optimality proofs for four previously open QAPLIB problems (tho40, wil50,
tai50b, and tai60b), and characterizing the remaining frontier.

\subsection{Revisiting the 2000 landmarks}\label{sec:landmarks}

Table~\ref{tab:landmarks} compares the classic $n = 30$--32 problems solved by
\cite{abgl} on a 2,500-CPU computational grid in 2000--2002 with \cognac running
on a single Apple M2~Pro laptop (8 worker processes, Accelerate BLAS). Every one
of those multi-year computations now finishes in seconds to minutes on one
machine. On nug30, the tree shrinks from $1.19\times 10^{10}$ nodes to 856 nodes
(a factor of $1.39\times 10^7$), CPU time drops by roughly $3.7\times 10^5$
relative to normalized HP9000~C3000 time, and wall time falls from 6.92~days
across 653 average workers to 82.8~seconds. On kra30b, nodes drop by
$3.05\times 10^6$ (from $5.14\times 10^9$ to 1,686) and wall time from
3.79~days to 110.1~seconds. On tho30---which required $3.43\times 10^{10}$
nodes and 17.48~C3000-years in \cite{abgl}---\cognac proves optimality in 11,205
nodes and 9.1~minutes of wall time (or 10,196 nodes with Rule~12, and 7,935
nodes with strong branching). One caveat applies to Table~\ref{tab:landmarks}:
the 2000 runs started from $\mathrm{BKV}+2$, whereas the 2026 M2 runs of
Table~\ref{tab:landmarks} started from the optimal value itself (proving
optimality only); all larger $n \ge 35$ runs in Sections~\ref{sec:fujii}
and~\ref{sec:open} start from $\mathrm{BKV}+1$ or $\mathrm{BKV}+2$ and must
also discover an optimal permutation. Complete first-proved dates and repository
commit hashes for all instances in Tables~\ref{tab:landmarks}, \ref{tab:fujii},
and~\ref{tab:large} are collected in Appendix~\ref{sec:timeline}.

Chronologically, \cognac's first certified $\DNN$ proof of nug30 closed on
October~29, 2026 in roughly 3~hours on four cores (commit \texttt{f8107dd5}) and
dropped to 20~minutes on a laptop later that day (\texttt{25bb3d39}). An
independent implementation of the certified $\DNN$ bound by the second author in
\texttt{jpgoux/nug30}---written from the first author's October~28--29 report
and credited in \texttt{src/dnn.c}---proved nug30 optimal on October~31 at
00:58~UTC in 5,550 nodes and 2~h~35~min on four cores (commit \texttt{272710f}),
improving to 1~h~30~min and 44~min~39~s later the same day (\texttt{2b80a0f});
the October~31 snapshot \texttt{4dbaac3} of \texttt{jpgoux/nug30} cited in
\cite{quads} already contained this certified $\DNN$ implementation. Subsequent
refinements in \cognac brought nug30 down to the 856-node, 587-CPU-second
(82.8~s wall) record of Table~\ref{tab:landmarks} (the 1,302-node,
1,667-CPU-second run in \cite[Table~3]{dnnplus} is a controlled fixed-settings
single-core ablation on a 4-core Xeon).

\begin{table}[t]\centering
\caption{Comparison on the classic $n = 30$--32 QAPLIB landmarks. 2000--2002
figures from \cite[Table~7]{abgl} (C3000-years normalized to an HP9000~C3000;
kra30a first solved in \cite{hhjgr}). 2026 figures from \cognac on an Apple
M2~Pro (8 workers, starting from the optimal value; kra32 solved without a
symmetry file).}\label{tab:landmarks}
\small\setlength{\tabcolsep}{4pt}
\begin{tabular}{lr@{\quad}rrr@{\quad}rrr}
\toprule
 & & \multicolumn{3}{c}{2000--2002 grid \cite{abgl}} & \multicolumn{3}{c}{2026 M2 (8 workers)}\\
Problem & OPT & Nodes & C3000 yr & Wall (d) & Nodes & CPU s & Wall s\\
\midrule
nug30 & 6,124 & $1.19\times 10^{10}$ & 6.94 & 6.92 & 856 & 587 & 82.8\\
kra30a & 88,900 & --- & --- & --- & 198 & 101 & 17.8\\
kra30b & 91,420 & $5.14\times 10^{9}$ & 2.67 & 3.79 & 1,686 & 651 & 110.1\\
kra32 & 88,700 & $1.67\times 10^{10}$ & 10.35 & 12.26 & 10,807 & 5,603 & 826.4\\
tho30 & 149,936 & $3.43\times 10^{10}$ & 17.48 & 17.18 & 11,205 & 3,942 & 544.0\\
\bottomrule
\end{tabular}
\end{table}

\begin{figure}[t]\centering
\begin{tikzpicture}
\begin{axis}[
  dls axis,
  width=0.94\textwidth,
  height=6.4cm,
  ymode=log,
  ymin=1, ymax=1e10,
  ytick={1,1e2,1e4,1e6,1e8,1e10},
  yminorgrids=false,
  xmin=0, xmax=24,
  xtick={0,2,4,6,8,10,12,14,16,18,20,22,24},
  xlabel={Tree depth},
  ylabel={Nodes},
  legend style={
    at={(0.5,1.04)}, anchor=south,
    legend columns=2,
    column sep=12pt,
    row sep=2pt,
    font=\footnotesize, text=vizInk, draw=none, fill=none,
  },
]
\addplot[
  line width=1.25pt, vizSlate, dashed,
  mark=*, mark size=2.0pt,
  mark options={solid, fill=white, draw=vizSlate, line width=0.8pt},
] coordinates {
  (0,1) (1,9) (2,225) (3,6120) (4,157947) (5,3300091) (6,42497088)
  (7,286494566) (8,956340170) (9,1937015498) (10,2660681036)
  (11,2614933119) (12,1984262473)
};
\addlegendentry{2000 nug30 ($\QPB$: $1.19\times 10^{10}$)}

\addplot[
  line width=1.4pt, vizNavy,
  mark=*, mark size=2.1pt,
  mark options={fill=vizNavy, draw=white, line width=0.5pt},
] coordinates {
  (0,1) (1,15) (2,635) (3,10448) (4,129528) (5,493230) (6,801045)
  (7,860244) (8,600899) (9,261786) (10,81472) (11,22693) (12,5265)
  (13,1064) (14,592) (15,252) (16,70)
};
\addlegendentry{2026 wil50 ($\DNNp$: $3.27\times 10^{6}$)}

\addplot[
  line width=1.4pt, vizCobalt,
  mark=square*, mark size=1.9pt,
  mark options={fill=vizCobalt, draw=white, line width=0.5pt},
] coordinates {
  (0,1) (1,12) (2,404) (3,12004) (4,120306) (5,432512) (6,733386)
  (7,729878) (8,421641) (9,180064) (10,62155) (11,19680) (12,6090)
  (13,1708) (14,351) (15,149) (16,1)
};
\addlegendentry{2026 tho40 ($\DNNp$: $2.72\times 10^{6}$)}

\addplot[
  line width=1.4pt, vizTeal,
  mark=triangle*, mark size=2.2pt,
  mark options={fill=vizTeal, draw=white, line width=0.5pt},
] coordinates {
  (0,1) (1,60) (2,295) (3,232) (4,684) (5,2240) (6,4455) (7,4482)
  (8,5141) (9,6188) (10,5508) (11,6800) (12,6615) (13,6332)
  (14,6185) (15,5484) (16,5912) (17,5646) (18,4958) (19,4115)
  (20,4797) (21,4200) (22,2496) (23,1520) (24,1073)
};
\addlegendentry{2026 tai60b ($\DNNp$: $9.99\times 10^{4}$)}

\addplot[
  line width=1.4pt, vizSky,
  mark=diamond*, mark size=2.3pt,
  mark options={fill=vizSky, draw=white, line width=0.5pt},
] coordinates {
  (0,1) (1,12) (2,438) (3,9702) (4,20514) (5,12654) (6,8219) (7,3456)
  (8,1890) (9,272) (10,66) (11,32) (12,31) (13,30) (14,29) (15,10)
};
\addlegendentry{2026 sko42 ($\DNNp$: $5.75\times 10^{4}$)}

\addplot[
  line width=1.4pt, vizIndigo,
  mark=pentagon*, mark size=2.2pt,
  mark options={fill=vizIndigo, draw=white, line width=0.5pt},
] coordinates {
  (0,1) (1,9) (2,208) (3,504) (4,108) (5,26)
};
\addlegendentry{2026 nug30 ($\DNNp$: $856$)}
\end{axis}
\end{tikzpicture}
\caption{Search-tree profiles (nodes by depth, log scale): the 2000 $\QPB$ tree
for nug30 (shown through depth~12) versus 2026 $\DNNp$ trees from $n = 30$ to
$n = 60$ (tiny optimal-path tails past depth~16 on tho40/wil50/sko42 and past
depth~24 on tai60b are omitted). Note the long, flat chain profile of tai60b
spanning depths~6--21.}\label{fig:alltrees}
\end{figure}
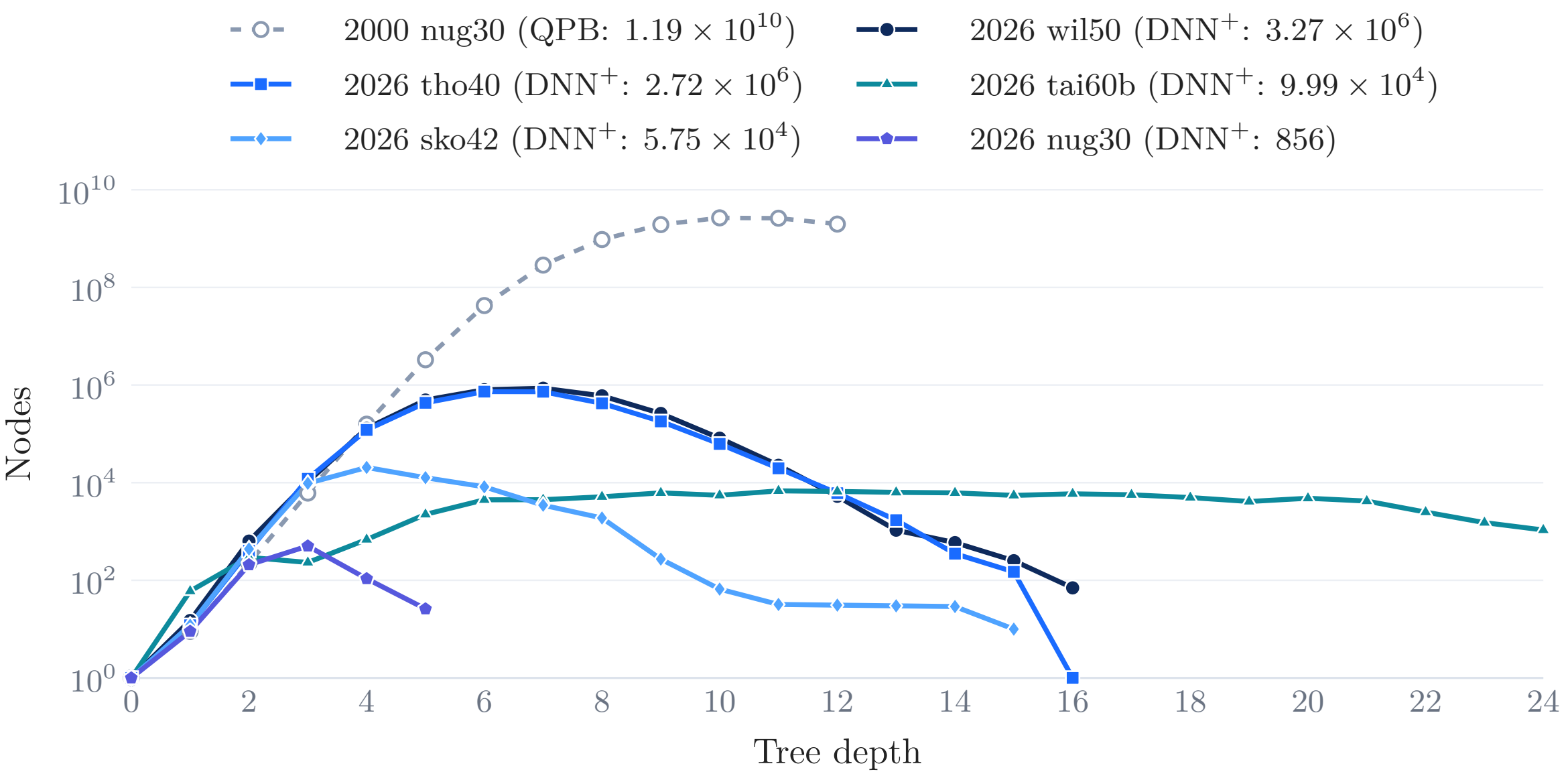

Table~\ref{tab:nug30levels} shows how the search tree of nug30 collapsed by
depth. In 2000, $\QPB$ fathomed 0\% of nodes through depth~3, 1.7\% at depth~4,
and 15.8\% at depth~5, forcing the tree to expand to $2.66\times 10^9$ nodes at
depth~10 and reach depth~27. With uncut $\DNN$ on AMD EPYC~9R14, 72.9\% of
depth-2 nodes and 97.0\% of depth-3 nodes fathom immediately, and the entire
tree terminates at depth~6 in 3,688 nodes. Adding the grid CP-ADMM cut phase
and Rule~11 fathoms 1 of the 9 depth-1 nodes outright and 91.4\% of depth-2
nodes, terminating at depth~5 in 856 nodes. Attributing the roughly
$3.7\times 10^5$ total CPU speedup on nug30: scalar single-core hardware
accounts for roughly $20\times$ over the HP9000~C3000, $\QPB$/B\&B refinements
account for $\sim 3\times$ (as measured on nug25), and $\DNNp$ together with
the new branching rules---and its alignment with modern single-precision dense
BLAS/matrix hardware, which yields a far larger FLOP multiplier over a 1999
workstation than scalar code---provides the remaining factor of roughly
$6\times 10^3$. Figure~\ref{fig:alltrees} places this collapse in perspective
alongside the much larger $n = 40$--60 instances solved below: even our largest
2026 tree (wil50, $n = 50$) has over $3{,}600\times$ fewer nodes than the 2000
nug30 tree.

\begin{table}[t]\centering
\caption{Level-by-level comparison on nug30: 2000 Condor/MW grid
\cite[Table~5.12]{brixius2000} (raw grid worker CPU~s, $\mathrm{UB}=6{,}126$)
against 2026 uncut $\DNN$ (EPYC~9R14, $\mathrm{UB}=6{,}124$) and 2026 $\DNNp$
with Rule~11 (Apple M2~Pro, $\mathrm{UB}=6{,}124$).}\label{tab:nug30levels}
\small\setlength{\tabcolsep}{3.5pt}
\begin{tabular}{r@{\quad}rrr@{\quad}rrr@{\quad}rrr}
\toprule
 & \multicolumn{3}{c}{2000 grid ($\QPB$)} & \multicolumn{3}{c}{2026 AWS ($\DNN$)} & \multicolumn{3}{c}{2026 M2 ($\DNNp$)}\\
Depth & Nodes & \%Fath. & CPU s & Nodes & \%Fath. & CPU s & Nodes & \%Fath. & CPU s\\
\midrule
0 & 1 & 0.0 & 25 & 1 & 0.0 & 1.7 & 1 & 0.0 & 0.1\\
1 & 9 & 0.0 & 609 & 9 & 0.0 & 52.1 & 9 & 11.1 & 166.8\\
2 & 225 & 0.0 & 17,612 & 225 & 72.9 & 674.6 & 208 & 91.4 & 210.6\\
3 & 6,120 & 0.0 & 398,354 & 1,624 & 97.0 & 1,054.6 & 504 & 99.2 & 159.2\\
4 & 157,947 & 1.7 & 2,934,065 & 1,287 & 98.7 & 580.1 & 108 & 99.1 & 42.3\\
5 & 3,300,091 & 15.8 & 19,752,635 & 442 & 99.1 & 156.1 & 26 & 100.0 & 7.4\\
6 & 42,497,088 & 39.5 & 59,055,117 & 100 & 100.0 & 24.5 & --- & --- & ---\\
7 & 286,494,566 & 61.4 & 82,612,511 & --- & --- & --- & --- & --- & ---\\
8 & 956,340,170 & 74.3 & 31,244,385 & --- & --- & --- & --- & --- & ---\\
9 & 1,937,015,498 & 82.1 & 41,471,872 & --- & --- & --- & --- & --- & ---\\
10 & 2,660,681,036 & 85.4 & 45,069,685 & --- & --- & --- & --- & --- & ---\\
11 & 2,614,933,119 & 87.4 & 32,951,942 & --- & --- & --- & --- & --- & ---\\
12 & 1,984,262,473 & 90.9 & 19,435,198 & --- & --- & --- & --- & --- & ---\\
13--27 & 1,406,520,069 & 92--94$^*$ & 10,605,502 & --- & --- & --- & --- & --- & ---\\
\midrule
Total & 11,892,208,412 & & 346,640,860$^\dagger$ & 3,688 & & 2,544.9 & 856 & & 586.8\\
\bottomrule
\end{tabular}
\\[2pt]
{\footnotesize $^*$92.1\%--93.7\% across depths 13--19; drops on the tiny
tail at depths 20--27. $^\dagger$Total raw worker CPU \cite[Table~5.7]{brixius2000};
the level-timer column sums to 345,549,513~s.}
\end{table}

\subsection{Previously solved larger benchmarks}\label{sec:fujii}

Table~\ref{tab:fujii} compares \cognac against the Lagrangian-DNN
branch-and-bound code of Fujii et al.\ \cite{fujii} (which ran on 1,728 to
5,184 Xeon Gold~6154 cores) on the three largest previously solved QAPLIB
problems in their Table~4: tai35b and tai40b (first solved via RLT2 on GPUs
\cite{goncalves}), and sko42 (first solved by \cite{fujii}), together with
nug30. On tai35b, tai40b, and sko42, all runs started from $\mathrm{BKV}+1$
or $\mathrm{BKV}+2$ and recovered the optimal solution. On tai35b and tai40b,
cluster-region cuts collapse the tree to fewer than a thousand
nodes---$2{,}840\times$ and $380\times$ fewer than \cite{fujii}---solving each
problem in under 1.5~CPU-hours on a 4-core machine (against 119,520 and 50,400
core-hours in \cite{fujii}). Each was verified a second time with an
independent region family, yielding 890 and 726 nodes respectively. (On tai30b,
the same method proved 637,117,113 in 363 nodes and 1,520~CPU~s on one core.)
On the $6\times 7$ grid problem sko42, our best cloud run (combining strong
branching at depths~0--1, Rule~10 at depth~2, and Rule~12 with $k = 2$ below)
proved 15,812 in 57,451 nodes and 278.7~EPYC core-hours---105$\times$ fewer
nodes than \cite{fujii} (whose wall time multiplied by 5,184 cores is 737,280
core-hours). Because the processors and accountings differ (ours is summed
solver CPU time; theirs is wall time times allocated cores), we report the
node reduction ratio and list both core-hour figures without a hardware-adjusted
speed ratio.

\begin{table}[t]\centering
\caption{Comparison with the DNN-based parallel solver of Fujii et al.\
\cite[Table~4]{fujii} on previously solved large QAPLIB instances. All runs
except nug30 (solved from the optimal value) recover the optimal solution from
$\mathrm{BKV}+1$ or $\mathrm{BKV}+2$.}\label{tab:fujii}
\small\setlength{\tabcolsep}{5pt}
\begin{tabular}{lr@{\quad}rr@{\quad}rr@{\quad}r}
\toprule
 & & \multicolumn{2}{c}{Fujii et al.\ \cite{fujii}} & \multicolumn{2}{c}{\cognac ($\DNNp$)} & Node\\
Problem & OPT & Nodes & Core h & Nodes & CPU h & reduction\\
\midrule
nug30$^*$ & 6,124 & 26,181 & 1,507 & 856 & 0.16 & $31\times$\\
tai35b & 283,315,445 & 2,620,547 & 119,520 & 922 & 1.47 & $2{,}840\times$\\
tai40b & 637,250,948 & 278,465 & 50,400 & 733 & 1.35 & $380\times$\\
sko42 & 15,812 & 6,019,419 & 737,280 & 57,451 & 278.7 & $105\times$\\
\bottomrule
\end{tabular}
\\[2pt]
{\footnotesize $^*$Our nug30 record used $\mathrm{UB} = 6{,}124$ on an M2~Pro;
tai35b and tai40b ran on a 4-core Xeon (development build); sko42 ran on AMD
EPYC~9R14. Fujii et al.\ core-hours are wall time $\times$ cores on Xeon
Gold~6154.}
\end{table}

\subsection{Solution of previously open QAPLIB problems}\label{sec:open}

Table~\ref{tab:solns} summarizes solutions for four QAPLIB instances for which,
to the best of our knowledge, no optimality proof had previously been
published: tai50b, tai60b, tho40, and wil50. Table~\ref{tab:large} summarizes
solution statistics for these instances, together with sko42 for comparison.
Before committing full fleets to these runs, we used a revised
branch-and-bound tree estimator (extending \cite{abgl,knuth} to handle
$\DNNp$'s 95\%--99\% fathoming rates via frontier sampling and survivor-only
dives) to gauge run sizes, paired with side-by-side evaluations on identical
sampled frontier subtrees to select parameter settings. Every run in
Table~\ref{tab:large} started from $\mathrm{BKV}+1$ (tai50b, tai60b) or
$\mathrm{BKV}+2$ (tho40, wil50, sko42), discovered an optimal permutation, and
proved that no better solution exists. All four newly proved optimal values
equal the long-standing QAPLIB best-known values.

\begin{table}[t]\centering
\caption{Previously open QAPLIB problems solved to proven optimality. Optimal
solutions are given as 1-based facility-to-location permutations
$\pi(1),\dots,\pi(n)$ (re-evaluated against the original QAPLIB data files).
Dates and commit hashes refer to the first cloud run of record.}\label{tab:solns}
\footnotesize\setlength{\tabcolsep}{4pt}
\begin{tabular}{lllr>{\raggedright\arraybackslash}p{3.25in}}
\toprule
Problem & Source & Date Solved & Value & Optimal Solution\\
\midrule
tai50b & 1995~\cite{taillard} &
  \begin{tabular}[t]{@{}l@{}}Nov 16, 2026\\\texttt{749b36b2}\end{tabular} &
  458,821,517 &
  6, 24, 15, 13, 22, 5, 30, 41, 14, 9, 17, 20, 26, 19, 47, 12, 16, 38, 18, 31,
  48, 21, 34, 27, 37, 49, 23, 11, 4, 32, 3, 8, 1, 33, 7, 43, 25, 29, 45, 28,
  40, 36, 44, 46, 2, 35, 50, 39, 10, 42\\
\midrule
tai60b & 1995~\cite{taillard} &
  \begin{tabular}[t]{@{}l@{}}Nov 18, 2026\\\texttt{316361fc}$^*$\end{tabular} &
  608,215,054 &
  33, 34, 50, 36, 24, 58, 25, 20, 30, 56, 40, 60, 1, 37, 55, 13, 18, 26, 44, 14,
  22, 10, 32, 19, 3, 49, 12, 47, 51, 21, 8, 11, 41, 17, 9, 23, 54, 15, 42, 2,
  38, 6, 28, 59, 46, 27, 39, 48, 7, 5, 57, 31, 4, 45, 52, 29, 43, 35, 53, 16\\
\midrule
tho40 & 1994~\cite{thonemann} &
  \begin{tabular}[t]{@{}l@{}}Nov 23, 2026\\\texttt{30b82149}\end{tabular} &
  240,516 &
  40, 2, 19, 23, 24, 7, 34, 3, 39, 14, 20, 15, 1, 10, 11, 17, 18, 28, 33, 16,
  30, 6, 12, 36, 9, 4, 22, 32, 21, 8, 29, 25, 38, 37, 5, 13, 26, 27, 35, 31\\
\midrule
wil50 & 1987~\cite{wilhelm} &
  \begin{tabular}[t]{@{}l@{}}Dec 1, 2026\\\texttt{28177ac8}$^\dagger$\end{tabular} &
  48,816 &
  1, 48, 40, 31, 15, 33, 47, 19, 9, 27, 14, 5, 32, 44, 3, 24, 38, 23, 12, 25,
  35, 29, 30, 16, 41, 45, 49, 43, 2, 20, 22, 10, 21, 6, 11, 37, 39, 8, 13, 26,
  46, 28, 42, 50, 17, 4, 34, 36, 18, 7\\
\bottomrule
\end{tabular}
\\[2pt]
{\footnotesize Commit hashes give the launch revision in \texttt{natebrix/qap}
(now \texttt{natebrix/cognac}). $^*$Coordinator relaunched at \texttt{8df95737}
after Spot reclamation. $^\dagger$Coordinator relaunched at \texttt{125ff0f7}
and \texttt{2b81342a}. An M2~Pro rehearsal of tai50b also closed on Nov 16,
2026 (\texttt{11094c69}); the reported runs in Table~\ref{tab:large} used
\texttt{b2b4c85a} for tai50b and \texttt{73e2f382} for tai60b.}
\end{table}

\begin{table}[t]\centering
\caption{Solution statistics for large QAPLIB problems solved by \cognac under
\candor on AMD EPYC~9R14 fleets. Wall time is post-initialization coordinator
wall time; serial root initialization time is shown in parentheses (its CPU is
included in EPYC core-h). Efficiency $\eta$ is defined by \eqref{eq:eta}. Newly
proved open instances are listed first.}\label{tab:large}
\small\setlength{\tabcolsep}{3.5pt}
\begin{tabular}{lr@{\,}rrrrrrr}
\toprule
Problem & $n$ & OPT proved & Nodes & Cut calls & EPYC h & Wall h (+init) & Slots & $\eta$\\
\midrule
tai50b$^*$ & 50 & 458,821,517 & 6,629 & 482 & 104.0 & 4.15 (+1.19) & 71 & 35.3\%\\
tai60b$^\dagger$ & 60 & 608,215,054 & 99,947 & 5,329 & 1,088.3 & 7.62 (+1.49) & 260 & 54.9\%\\
tho40 & 40 & 240,516 & 2,720,424 & 225,636 & 6,794.6 & 27.57 (+3.42) & 263 & 93.7\%\\
wil50 & 50 & 48,816 & 3,269,588$^\ddagger$ & 269,576 & 30,117.7 & 125.23 (+0.00) & 263 & 91.4\%\\
\midrule
sko42 & 42 & 15,812 & 57,451 & 4,008 & 278.7 & 5.58 (+2.05) & 71 & 70.4\%\\
\bottomrule
\end{tabular}
\\[2pt]
{\footnotesize $^*$Best cloud run; first proved in 8,216 nodes / 132.7~EPYC~h
and solved on an M2~Pro laptop in 5,085 nodes / 50.7~M2~Pro core-h / 7.6~h wall.
$^\dagger$Rule~9 throughout; first proved in 331,149 nodes / 3,596.9~EPYC~h /
30.35~h wall on 128 slots ($\eta = 92.6\%$).
$^\ddagger$Bounded nodes; 3,269,975 including 387 nodes discarded at pop after
incumbent discovery.}
\end{table}

\paragraph{tai50b.}
Posed by Taillard \cite{taillard}, tai50b has 50 locations in tight, nearly
collinear clusters. The best published lower bound was 431,245,612 (6.01\%
gap), and Fujii et al.\ \cite{fujii} projected $5.5\times 10^7$ nodes with the
plain DNN bound. With 61 cluster regions, $\DNNp$ raised the root bound on EPYC
to 455,451,615 (closing 87.8\% of the published gap at the root alone; cf.\
455,449,197 on macOS/Accelerate in \cite[Table~5]{dnnplus}) and fathomed 40 of
the 50 depth-1 children. We have solved tai50b six times from
$\mathrm{UB} = 458{,}821{,}518$: first on a laptop rehearsal (8,206 nodes,
68.8~M2~Pro core-h) and on a single 64-core cloud instance (8,216 nodes,
132.7~EPYC core-h, 4.4~h wall after a 71-minute root pass), then down to 6,629
nodes / 104.0~EPYC core-h with Rule~9 everywhere, and 5,085 nodes / 50.7~M2~Pro
core-h (7.6~h wall) on an M2~Pro laptop with tuned cut give-ups.

\paragraph{tai60b.}
With 86 cluster regions and a 3,000-iteration cut phase at the root, $\DNNp$
lifted tai60b's root bound from the best published 592,829,061 to 605,315,697
(closing 81.2\% of the gap; at 6,000 iterations it reaches 606,041,781 / 86\%
in \cite[Table~5]{dnnplus}). We first proved tai60b optimal in 331,149 nodes
and 3,596.9~EPYC core-hours (30.35~h wall on 128 slots, $\eta = 92.6\%$) using
a recipe that switched to Rule~2 at depth~$\ge 7$. Re-running with Rule~9
throughout on 260 slots (absorbing three worker reclamations) repeated
depths~0--7 identically (12,449 nodes) and proved 608,215,054 in 99,947 nodes,
1,088.3~EPYC core-hours, and 7.62~hours wall time ($\eta = 54.9\%$, zero popped
discards). Phase-1 $\DNN$ consumed 46.3\% of CPU (93,970 fathoms), the cut
phase 52.2\% (5,329 calls, 3,056 fathoms), and $\QPB$ 647 fathoms at
depths~13--56. The tree forms a long, flat chain spanning depths~6--21
(4,100--6,800 nodes per depth, Figure~\ref{fig:alltrees}), with 61.9\% of CPU
in depths~8--17.

\paragraph{tho40.}
Posed by Thonemann and B\"olte \cite{thonemann}, tho40 places 40 facilities on
a $5\times 8$ Manhattan grid (12 root symmetry orbits; best published lower
bound 226,522, 5.82\% gap; Fujii et al.\ projected $3.7\times 10^7$ nodes). An
earlier attempt without regional cuts had accumulated 3.33~million nodes and
3,232~EPYC core-hours in 51~hours with 61,541 open nodes remaining (projected
at 25,000 to 31,000~EPYC core-hours) before we stopped it. Enabling the
$5\times 8$ grid CP-ADMM cut phase, economic handover, and strong branching at
depths~0--1 on 263 slots solved tho40 completely in 2,720,424 nodes,
6,794.6~EPYC core-hours (0.78~core-years), and 27.57~hours wall time (+3.42~h
serial root pass, $\eta = 93.7\%$, 7 worker replacements). Phase-1 $\DNN$ took
55.0\% of CPU (fathoming 2,494,780 nodes), the cut phase 44.2\% (225,636 calls,
146,190 fathoms), strong branching 0.29\% (13 nodes, 3,216 child solves), and
$\QPB$ 6 fathoms at depths 21--28 ($m \in [12, 19]$).

\paragraph{wil50.}
Posed by Wilhelm and Ward \cite{wilhelm}, wil50 is a dense $5\times 10$ grid
problem (90\% nonzero flows, 15 root symmetry orbits; best published lower
bound 48,126, 1.41\% gap; Fujii et al.\ projected $2.1\times 10^7$ nodes). Our
production run used 263 slots with depth-1 strong branching (15 nodes, 4,080
child solves, 101.6~EPYC core-h = 0.34\% of CPU), full-line Rule~10 at depth~2,
Rule~9 ($k = 2$) below, and the $5\times 10$ grid cut phase with three Dykstra
sweeps per iteration, guarded CP-ADMM extrapolation, and economic handover.
Over 5.22~days of wall time (125.23~hours, 157,418 merged units, $\eta =
91.4\%$, 23 worker replacements), it proved 48,816 optimal in 3,269,588 bounded
nodes (3,269,975 including 387 popped after incumbent discovery) and
30,117.7~EPYC core-hours (3.44~core-years). Phase-1 $\DNN$ consumed 53.9\% of
CPU (3,000,003 fathoms) and the cut phase 45.2\% (269,576 calls, 195,511
fathoms); $\QPB$ fathomed 7 nodes at depths 27--38 ($m \in [12, 23]$).

\paragraph{Verification of the optimality proofs.}
Because an optimality proof over millions of distributed nodes rests on both
bound validity and search completeness, we summarize precisely what has been
verified and what remains open. First, every $\DNN$ and $\DNNp$ fathom carries
the double-precision Cholesky and Gilmore--Lawler certificate with explicit
rounding margins derived and validated in \cite[Appendices~A and~B]{dnnplus}. Second, every run in
Table~\ref{tab:large} started from $\mathrm{BKV}+1$ or $\mathrm{BKV}+2$,
discovered an optimal permutation, and had its objective re-evaluated directly
from the original integer QAPLIB matrices by the coordinator before acceptance;
for tai50b and tai60b, the enumerated optimal leaves match QAPLIB's published
permutations (Table~\ref{tab:solns}) in all 47 and 57 fixed locations
respectively. Third, a run completes only when no work unit remains pending,
and automated fault-injection tests confirm bit-for-bit identical node and
fathom counts between serial and distributed runs under exact double-precision
warm-state shipping (while production runs use single-precision warm states
with independently certified bounds, Section~\ref{sec:coord}). Fourth, before
the grid solves, a guided ``path check'' descended a best-known permutation and
confirmed that no ancestor was falsely fathomed for tho40, sko42 (under an
earlier recipe), and wil50 (where the leaf enumerated a second optimal
permutation of value 48,816); this check was run without strong branching on
tho40 and wil50 and was not run on tai50b or tai60b. Fifth, tree-completeness
audits confirmed zero orphans, zero duplicates, and zero missing units across
all five problems: full per-node trace checks (verifying every parent link and
every branched node's child count) passed on tai50b (8,225 records on the
initial cloud solve), sko42 (128,540 records on the initial cloud solve), and
both solves of tai60b (331,154 records on the initial solve and 99,947 records
on the Rule~9 solve, matching its published coordinator tree), while the
published coordinator trees for tho40 (2,720,525 records = 2,720,424 bounded
nodes + 101 popped discards) and wil50 (3,269,975 = 3,269,588 + 387) likewise
confirmed zero orphans, zero duplicates, and zero missing units. Finally,
tai50b has been solved six times (across two processor architectures), sko42
four times, and tai60b twice (matching all 12,449 nodes through depth~7 to four
decimal places and exploring disjoint trees below depth~8), always yielding the
same optimum, whereas tho40 and wil50 have been solved once each, and the deep
$\QPB$ fathoms (at most 7 on the grid solves, 42 on tai50b, and 647 on tai60b)
and static symmetry files remain trusted floating-point code.

\begin{figure}[t]\centering
\begin{tikzpicture}
\begin{axis}[
  dls axis,
  name=leftplot,
  width=0.45\textwidth,
  height=5.4cm,
  ybar,
  bar width=6.2pt,
  ymin=0, ymax=2200,
  ytick={0,500,1000,1500,2000},
  xmin=-0.6, xmax=13.6,
  xtick={0,2,4,6,8,10,12},
  xlabel={Tree depth},
  ylabel={EPYC core-hours},
  title={{\textbf{tho40}} {\color{vizMuted}\footnotesize (6,795 EPYC h)}},
]
\addplot[fill=vizCobalt, draw=none] coordinates {
  (0,3.4) (1,18.3) (2,23.0) (3,208.6) (4,857.9) (5,1700.3) (6,1897.2)
  (7,1305.5) (8,542.6) (9,178.7) (10,45.3) (11,10.6) (12,2.4) (13,0.6)
};
\end{axis}
\begin{axis}[
  dls axis,
  at={(leftplot.east)}, anchor=west, xshift=1.8cm,
  width=0.45\textwidth,
  height=5.4cm,
  ybar,
  bar width=6.2pt,
  ymin=0, ymax=8500,
  ytick={0,2000,4000,6000,8000},
  xmin=-0.6, xmax=13.6,
  xtick={0,2,4,6,8,10,12},
  xlabel={Tree depth},
  ylabel={EPYC core-hours},
  title={{\textbf{wil50}} {\color{vizMuted}\footnotesize (30,118 EPYC h)}},
]
\addplot[fill=vizNavy, draw=none] coordinates {
  (0,0.0) (1,107.7) (2,64.5) (3,622.6) (4,2811.1) (5,6182.0) (6,7592.7)
  (7,6799.8) (8,3904.0) (9,1489.0) (10,410.2) (11,105.3) (12,21.4) (13,4.1)
};
\end{axis}
\end{tikzpicture}
\caption{Distribution of total EPYC core-hours by depth for tho40 (left) and
wil50 (right). Over 92\% of all work occurs in depths~4--9, where fathoming
rises from 90\% to 99.3\%.}\label{fig:profile}
\end{figure}
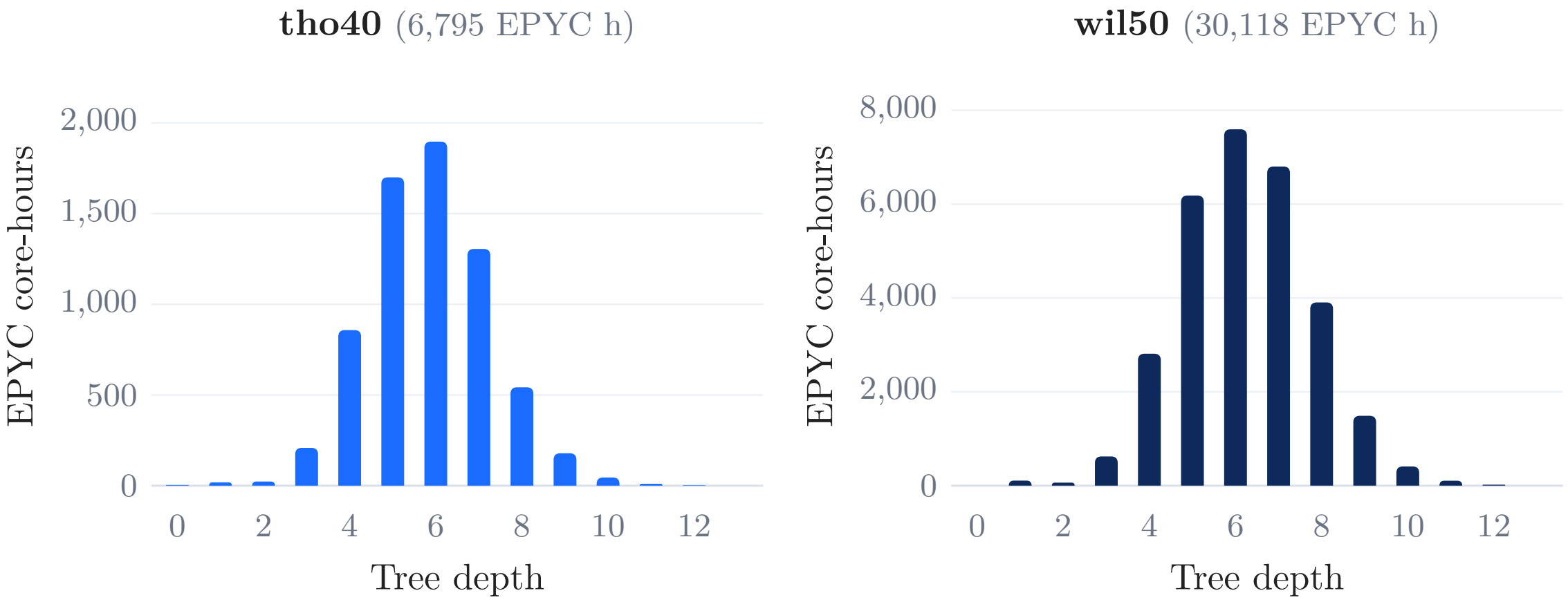

Table~\ref{tab:tho40wil50} and Figure~\ref{fig:profile} give the level-by-level
profiles of tho40 and wil50. Their depth profiles are closely aligned: both
peak at depths~6--7 (holding over half of all nodes, 51\%--54\%, and nearly
half of all CPU, 47\%--48\%), achieve $>90\%$ fathoming by depth~4 and $>98\%$
from depth~7 down, and perform virtually all pruning through Phase-1 $\DNN$
(often armed with inherited cut pools) and Stage-3 $\DNNp$ cuts.

\begin{table}[t]\centering
\caption{Level-by-level statistics for tho40 and wil50. Total fathoms at
depth~$d$ equal $\DNN + \text{Cut}$ fathoms (plus 6 and 7 $\QPB$ fathoms
respectively at depths 21--38, and 101 and 387 popped discards).}\label{tab:tho40wil50}
\footnotesize\setlength{\tabcolsep}{3.5pt}
\begin{tabular}{r@{\quad}rrrrr@{\quad}rrrrr}
\toprule
 & \multicolumn{5}{c}{tho40 (6,794.6 EPYC h)} & \multicolumn{5}{c}{wil50 (30,117.7 EPYC h)}\\
Depth & Nodes & \%Fath. & Cut calls & Cut fath. & CPU h & Nodes & \%Fath. & Cut calls & Cut fath. & CPU h\\
\midrule
0 & 1 & 0.0 & 0 & 0 & 3.4 & 1 & 0.0 & 0 & 0 & 0.0\\
1 & 12 & 0.0 & 12 & 0 & 18.3 & 15 & 0.0 & 15 & 0 & 107.7\\
2 & 404 & 19.3 & 380 & 54 & 23.0 & 635 & 65.2 & 381 & 160 & 64.5\\
3 & 12,004 & 72.7 & 5,491 & 2,217 & 208.6 & 10,448 & 73.6 & 4,026 & 1,262 & 622.6\\
4 & 120,306 & 90.0 & 26,774 & 14,742 & 857.9 & 129,528 & 91.7 & 20,731 & 10,006 & 2,811.1\\
5 & 432,512 & 95.2 & 55,065 & 34,107 & 1,700.3 & 493,230 & 96.4 & 47,495 & 29,694 & 6,182.0\\
6 & 733,386 & 97.1 & 63,936 & 42,469 & 1,897.2 & 801,045 & 97.6 & 65,084 & 45,532 & 7,592.7\\
7 & 729,878 & 98.3 & 43,280 & 30,503 & 1,305.5 & 860,244 & 98.4 & 63,665 & 49,688 & 6,799.8\\
8 & 421,641 & 98.7 & 20,132 & 14,505 & 542.6 & 600,899 & 99.0 & 40,932 & 34,698 & 3,904.0\\
9 & 180,064 & 98.9 & 7,443 & 5,438 & 178.7 & 261,786 & 99.3 & 18,570 & 16,582 & 1,489.0\\
10 & 62,155 & 98.9 & 2,217 & 1,561 & 45.3 & 81,472 & 99.4 & 6,168 & 5,599 & 410.2\\
11 & 19,680 & 98.9 & 637 & 427 & 10.6 & 22,693 & 99.7 & 1,889 & 1,754 & 105.3\\
12 & 6,090 & 99.0 & 167 & 106 & 2.4 & 5,265 & 99.5 & 414 & 386 & 21.4\\
13 & 1,708 & 99.2 & 60 & 47 & 0.6 & 1,064 & 98.5 & 94 & 78 & 4.1\\
14 & 351 & 98.3 & 16 & 10 & 0.1 & 592 & 98.8 & 52 & 45 & 1.8\\
15+ & 232 & --- & 26 & 4 & 0.1 & 671 & --- & 60 & 27 & 1.2\\
\midrule
Total & 2,720,424 & & 225,636 & 146,190 & 6,794.6 & 3,269,588 & & 269,576 & 195,511 & 30,117.7\\
\bottomrule
\end{tabular}
\end{table}

\subsection{The open frontier}\label{sec:frontier}

The ste36a/b/c backboard-wiring problems, highlighted in \cite{abgl} as an
outstanding open challenge, were subsequently solved by Brixius and
Anstreicher \cite{ba04} and Nystr\"om \cite{nystrom}. Today, three classes of
remaining QAPLIB problems mark the frontier of our approach:
\begin{itemize}
\item \emph{sko49 ($7\times 7$ grid, best known 23,386).} With a root $\DNNp$
  gap of 2.24\% (versus 1.06\% on wil50) and depth-3 first-solve fathoming of
  roughly 21\% against 74\% on wil50, sko49 produces a larger search tree than
  wil50 and remains open.
\item \emph{tai80b ($n = 80$, best known 818,415,043).} Cluster regions closed
  only 46\% of the published root gap (to 801.4M against tai60b's 81\%);
  multi-direction 2D regions doubled iteration cost and required 8~GiB RAM per
  process without closing the deficit. Under current regions, tai80b remains
  out of reach.
\item \emph{Unstructured instances (tai$n$a, $n \ge 35$).} Because uniformly
  random distance matrices lack cut-semimetric decompositions, $\DNNp$ reduces
  to plain $\DNN$. While tai25a and tai30a have been solved \cite{fujii},
  larger random instances beginning at tai35a remain open.
\end{itemize}

\section{Conclusions}\label{sec:concl}

In 2000 \cite{abgl}, solving nug30 and tho30 required three reinforcing
advances: a stronger lower bound ($\QPB$), a branch-and-bound algorithm
engineered around that bound, and an efficient parallel implementation on
computational grids. The same triad---evolved in \cite{dnnplus}, \cognac, and
\candor for a different algorithmic regime---brought tho40, wil50, tai50b, and
tai60b within reach.

Moving from $\QPB$ to $\DNNp$ \cite{dnnplus} shifted every scale of the search:
node cost rose by three orders of magnitude while search trees shrank by three
to seven orders of magnitude, $\QPB$ reduced-cost pruning vanished across the
top half of the tree, and fathoming exceeded 95\% at peak depths (and 97\%
overall). Every layer of the 2000 architecture had to adapt: three-stage
bounding with geometric give-ups and economic cut-phase handovers; branching
rules in \cognac combining full-matrix covariance, smooth dual scores,
self-calibrating exponential size scores, and $\DNN$ strong branching with
exact early abandonment; and the stateless reclaimable-cloud architecture of
\candor, backed by a deduplicated parent-state store capable of handling
multi-megabyte warm states at over 91\% parallel efficiency.

Several directions remain open. First, while every $\DNN$ and $\DNNp$ fathom
carries explicit floating-point safety margins, our $\QPB$ bounds, $\QPB$
eliminations, and symmetry files remain standard floating-point code; directed
rounding or interval verification of the full proof trace would close that gap.
Second, the dense single-precision linear algebra inside $\DNNp$ is well suited
to GPUs, which could reduce wall times on sko49 and larger grids.
Third, finding valid cutting-plane families for unstructured distance matrices
(such as tai$n$a, $n \ge 35$) and tighter decompositions for larger clustered
instances (such as tai80b) remains a compelling challenge.

\appendix
\section{Chronology of milestones and optimality proofs}\label{sec:timeline}

Table~\ref{tab:timeline} collects the chronological sequence of key algorithm
milestones and first optimality proofs across all instances reported in
Tables~\ref{tab:landmarks}, \ref{tab:fujii}, \ref{tab:solns}, and
\ref{tab:large}, together with their GitHub commit hashes in
\texttt{natebrix/cognac} (formerly \texttt{natebrix/qap}) and, where
applicable, the later record runs reported in the main tables.

\begin{table}[ht]\centering
\caption{Chronology of certified $\DNN$/$\DNNp$ milestones and first optimality
proofs (2026). All commit hashes refer to \texttt{natebrix/cognac} except
$^*$, which refers to \texttt{jpgoux/nug30}.}\label{tab:timeline}
\footnotesize\setlength{\tabcolsep}{4.5pt}
\begin{tabular}{lll>{\raggedright\arraybackslash}p{4.05in}}
\toprule
Date & Scope & Commit & Milestone / optimality proof\\
\midrule
Oct 28 & $\DNN$ bound & \texttt{a57cc962} & Standalone certified $\DNN$ lower bound in C++ (\texttt{latest/dnn.C})\\
Oct 28 & B\&B & \texttt{f5e5c516} & Certified $\DNN$ bound integrated into \cognac branch and bound\\
Oct 29 & nug30 & \texttt{f8107dd5} & First \cognac certified $\DNN$ proof ($\sim$3~h, 4 cores; 20~min laptop \texttt{25bb3d39}; Table~\ref{tab:landmarks} record \texttt{f3666c27}, Nov~23)\\
Oct 31 & nug30 & \texttt{272710f}$^*$ & Independent \texttt{jpgoux/nug30} proof (00:58~UTC, 5,550 nodes, 2~h~35~min; 44~min~39~s in \texttt{2b80a0f}; snapshot \texttt{4dbaac3} cited in \cite{quads})\\
Oct 31 & $\DNNp$ cuts & \texttt{5e59c70c} & Regional triangle inequalities introduced into \cognac\\
\midrule
Nov 7 & kra30a & \texttt{afe298b5} & First proved (198 nodes, 17.8~s wall on M2~Pro; Table~\ref{tab:landmarks})\\
Nov 7 & kra30b & \texttt{afe298b5} & First proved (3,446 nodes); Table~\ref{tab:landmarks} Rule~9 run \texttt{9a2a664c} (Nov~8)\\
Nov 7 & tho30 & \texttt{abe88e97} & First proved (18,410 nodes); Table~\ref{tab:landmarks} run \texttt{e536afe1} (Nov~10)\\
Nov 8 & kra32 & \texttt{d2dd17b4} & First proved (no symmetry); Table~\ref{tab:landmarks} Rule~9 run \texttt{9a2a664c} (Nov~8)\\
Nov 15 & tai30b & \texttt{0f6b813a} & First proved with cluster-region cuts (363 nodes, 1,520~CPU~s; committed Nov~16)\\
Nov 16 & tai35b & \texttt{0f6b813a} & First proved (922 nodes, 1.47~CPU~h; Table~\ref{tab:fujii})\\
Nov 16 & tai40b & \texttt{0f6b813a} & First proved (733 nodes, 1.35~CPU~h; Table~\ref{tab:fujii})\\
Nov 16 & tai50b & \texttt{749b36b2} & First cloud proof (8,216 nodes; M2~Pro \texttt{11094c69}); Table~\ref{tab:large} run \texttt{b2b4c85a} (Dec~2)\\
Nov 18 & tai60b & \texttt{316361fc} & First proved (331,149 nodes; Table~\ref{tab:solns}); Table~\ref{tab:large} Rule~9 run \texttt{73e2f382} (Dec~5)\\
Nov 20 & sko42 & \texttt{4c0e166a} & First proved (539~EPYC~h); Tables~\ref{tab:fujii} and~\ref{tab:large} run \texttt{13a65628} (Dec~2)\\
Nov 23 & tho40 & \texttt{30b82149} & First proved (2,720,424 nodes, 6,794.6~EPYC~h; Tables~\ref{tab:solns} and~\ref{tab:large})\\
Dec 1 & wil50 & \texttt{28177ac8} & First proved (3,269,588 nodes, 30,117.7~EPYC~h; Tables~\ref{tab:solns} and~\ref{tab:large})\\
\bottomrule
\end{tabular}
\end{table}

\section*{Acknowledgments}
We extend our sincere thanks and gratitude to Kurt Anstreicher, Jeffrey
Linderoth, and Stephen Wright not only for useful suggestions regarding this
work, but for many years of mentorship and guidance.

\section*{Declaration on the Use of Artificial Intelligence}
During the development of the methods, software, and manuscript, the authors
used large language model agents---specifically Claude (Anthropic; models Fable
5.2 and Opus 5.5), Codex (OpenAI; model GPT-6), and Gemini (Google; model
Neon)---under continuous author direction. These systems assisted with
exploring algorithmic variants (including regional cut constructions and
branching heuristics), software engineering for \cognac and \candor, designing
and analyzing computational experiments, drafting and revising manuscript text
from author guidance and repository records, and generating tables and plots
from archived run outputs.

No AI system is an author of this paper. No mathematical claim, citation, or
computational result relies on unverified AI output. All theorems, derivations,
and rounding analyses were checked directly by the authors; every reported
optimality proof rests on independently certified lower bounds and exact
integer re-evaluation of incumbent permutations against the original QAPLIB
data files; and all literature citations and benchmark figures were verified
against primary sources. The authors directed all technical and editorial
decisions, reviewed and edited all code and prose, and take full
responsibility for the accuracy, originality, and integrity of this work.

The complete history of the work, including every commit, run log, and the
requests that led to each change, is public at
\url{https://github.com/natebrix/cognac}; commit identifiers for the results in
this paper are given on \url{https://nathanbrixius.com/cognac}.

\end{document}